\documentclass[11pt,oneside]{amsart}

\usepackage[left=1in,right=1in,top=1in,bottom=1in,marginparwidth=0.8in]{geometry}

\usepackage{mathtools}
\usepackage{bbm}
\usepackage{amssymb,amsfonts,amsmath,amsthm}
\allowdisplaybreaks
\usepackage[mathscr]{eucal}
\usepackage{mathrsfs}
\usepackage{stmaryrd}
\usepackage{colonequals}

\usepackage{verbatim}
\usepackage{calc}
\usepackage{graphicx}
\usepackage{upgreek}
\usepackage{dirtytalk}
\usepackage{phonetic}
\usepackage{enumitem}

\usepackage[colorlinks=true, citecolor=blue, linkcolor=blue, urlcolor=blue]{hyperref}
\usepackage[alphabetic]{amsrefs}
\usepackage{cleveref}

\newlist{defnum}{enumerate}{1}
\setlist[defnum]{label=(\roman*), ref=\thedefn(\roman*)}

\usepackage{mathdots}
\usepackage{tikz-cd}
\usepackage{float}
\usetikzlibrary{calc}
\usetikzlibrary{decorations.markings, arrows.meta}

\usepackage{pgfplots}
\pgfplotsset{compat=1.18}
\usepgfplotslibrary{colorbrewer, fillbetween}

\title{Tangent Structures in $\Cinf$-Algebraic Geometry}
\author{Ivan Reid}
\date{\today}

\swapnumbers
\numberwithin{equation}{section}

\makeatletter
  \let\c@subsection\c@equation
\makeatother

\theoremstyle{plain}
\newtheorem{thm}[subsection]{Theorem}
\newtheorem*{thm*}{Theorem}
\newtheorem{prop}[subsection]{Proposition}
\newtheorem*{prop*}{Proposition}
\newtheorem{cor}[subsection]{Corollary}
\newtheorem*{cor*}{Corollary}
\newtheorem{lemma}[subsection]{Lemma}
\newtheorem*{lemma*}{Lemma}

\newtheorem*{claim*}{Claim}

\theoremstyle{remark}
\newtheorem{rem}[subsection]{Remark}
\newtheorem*{rem*}{Remark}
\newtheorem{exam}[subsection]{Example}
\newtheorem*{exam*}{Example}

\newtheorem{defn}[subsection]{Definition}

\newtheorem{construction}[subsection]{Construction}
\newtheorem{notation}[subsection]{Notation}

\theoremstyle{plain}

\newcommand{\id}{\operatorname{id}}

\newcommand{\End}{{\operatorname{End}}}
\newcommand{\Hom}{{\operatorname{Hom}}}

\newcommand{\Spec}{\operatorname{Spec}}
\newcommand{\Sym}{\operatorname{Sym}}

\newcommand{\ob}{\operatorname{ob}}

\newcommand*{\mf}{\mathfrak}

\newcommand{\catname}{\mathsf}
\newcommand{\ssep}{\mid}

\newcommand{\Caff}{\catname{C}^\infty\catname{Aff}}
\newcommand{\Cinf}{C^{\infty}}
\newcommand{\Cinfring}{\catname{C}^{\infty}\catname{Ring}}

\newcommand{\Cinfringop}{\Cinfring^{\catname{op}}}

\newcommand{\Dual}{\mathbb{R}[\epsilon]}
\newcommand{\FOmega}{\mathcal{F}\Omega^1}
\newcommand{\Rn}{\mathbb{R}^n}

\newcommand{\R}{\mathbb{R}}
\newcommand{\phiO}{\varphi_M}
\newcommand{\thetaO}{\theta_M}

\newcommand{\LCRS}{\catname{LC}^\infty\catname{RS}}

\newcommand{\cF}{{\mathcal F}}

\newcommand{\cM}{{\mathcal M}}
\newcommand{\cN}{{\mathcal N}}

\newcommand{\cT}{{\mathcal T}}
\newcommand{\cX}{{\mathcal X}}

\newcommand{\scA}{\mathscr{A}}
\newcommand{\scB}{\mathscr{B}}

\newcommand{\scL}{\mathscr{L}}
\newcommand{\scM}{\mathscr{M}}
\newcommand{\scO}{\mathscr{O}}

\newcommand{\scT}{\mathscr{T}}

\newcommand{\N}{\mathbb{N}}

\newcommand{\Z}{\mathbb{Z}}

\newcommand{\T}{\mathbb{T}}

\begin{document}

\begin{abstract}
    We show that the category of $\Cinf$-rings, the opposite 
    of the category of $\Cinf$-rings, and the 
    category of affine $\Cinf$-schemes are 
    tangent categories. The tangent structures 
    on the latter two categories are representable, with infinitesimal
    objects $\Dual$ and $\Spec\Dual$ respectively.
    We also compare the resulting tangent bundle
    functors to the manifold tangent bundle
    and the tangent locus of Moerdijk and Reyes, and compute some
    examples of spaces that are not manifolds.
\end{abstract}

\maketitle

\tableofcontents

\section{Introduction}
The goal of this paper is to construct a tangent structure
on the category $\Caff$ of affine $\Cinf$-schemes and to
prove some properties about the resulting tangent bundle functor,
including a comparison to the manifold tangent bundle.
$\Cinf$-schemes were originally defined by Dubuc \cite{Du}. 
At the time, $\Cinf$-rings were most often
used to construct models of synthetic differential
geometry. Joyce further developed the theory of $\Cinf$-algebraic
geometry to describe singular spaces in differential geometry \cite{J}.

A \emph{tangent structure} $\T$ on a category $\cM$ consists of a 
functor $T:\cM\rightarrow\cM$ together with a collection
of natural transformations. This data
is subject to a number of axioms designed to mimic the behavior
of the tangent bundle functor on the category of smooth manifolds.
The pair $(\cM, \T)$ is called a \emph{tangent category}.  
Familiar geometric concepts such as vector fields, Lie brackets, 
and connections can be defined directly in terms of the tangent structure $\T$.
The idea here is that this allows one to do a version of
differential geometry in the category $\cM$.
Tangent categories were originally defined by Rosick\'{y}
\cite{R} in 1984. 
In the 2010s, the theory was extended
by Cockett, Cruttwell \cite{CC}, and many others.

The category of smooth manifolds together with the 
manifold tangent bundle functor is the canonical example 
of a tangent category. Tangent categories
also arise in algebraic geometry over commutative rings.
The category of commutative $R$-algebras $\catname{CAlg}_R$ 
together with the functor $-\otimes_R R[\epsilon]:\catname{CAlg}_R
\rightarrow\catname{CAlg}_R$ is a tangent category.
The functor $-\otimes_R R[\epsilon]$ admits a left adjoint 
$\Sym\Omega_{-}^1$
given by taking the symmetric algebra of the module of 
K\"{a}hler differentials
\begin{align*}
    \Sym\Omega_{-}^1:\catname{CAlg}_R \leftrightarrows \catname{CAlg}_R : -\otimes_R R[\epsilon].
\end{align*} 
Reinterpreting $\Sym\Omega_{-}^1$ as an endofunctor on the 
opposite category, we obtain a \emph{dual tangent structure} on
$\catname{CAlg}_R^\catname{op}$. 
Because the spectrum functor induces an equivalence of categories
\begin{align*}
    \Gamma:\catname{CAff}\leftrightarrows \catname{CAlg}_R^\catname{op}:\Spec,
\end{align*}
the category $\catname{CAff}$ of affine schemes
is a tangent category with tangent functor 
$\Spec(\Sym\Omega^1_{-})$.
Sometimes a tangent structure on a category may be
\emph{representable}, which in particular implies
that its tangent bundle functor is naturally 
isomorphic to exponentiation by a fixed object.
Both $\catname{CAlg}_R^{\catname{op}}$ and
$\catname{CAff}$ are representable tangent categories, with tangent
bundle functors naturally isomorphic to exponentiation
by $R[\epsilon]$ and $\Spec R[\epsilon]$ respectively.
For complete details, see \cite{CC}, \cite{CL}, and \cite{LL}. 

In this paper, we carry out an analogue of this argument
in the setting of algebraic geometry over $\Cinf$-rings.
We begin by showing that $\Cinfring$ is a tangent category
with tangent functor $-\otimes_\infty \Dual:\Cinfring\rightarrow
\Cinfring$.
It is enough to construct a strong monoidal functor
$(\catname{Weil}_1, \otimes_\R) \rightarrow (\Cinfring, \otimes_\infty)$
preserving a certain class of limits by a reformulation 
of a theorem of Leung \cite{L} found in \cite{LL}.
Constructing such a functor will require us to explain
why Weil algebras are $\Cinf$-rings, some 
useful facts about maps in $\Cinfring$ whose source or target 
is a Weil algebra, and how 
to compute limits and colimits of Weil algebras when
considered as objects of $\Cinfring$.

Lerman and Louis \cite{ELRL} have constructed a free-forgetful
adjunction
\begin{align*}
    \cF:\catname{Mod}_\scA \leftrightarrows \scA/\Cinfring: U
\end{align*}
corresponding to a fixed $\Cinf$-ring $\scA$. One thinks
of $\cF$ as the symmetric algebra of a module over $\scA$.
We will argue that $\Cinfringop$ admits a dual tangent 
structure with tangent bundle functor 
$\FOmega_{-}:\Cinfringop\rightarrow\Cinfringop$,
where $\Omega_{-}^1$ denotes the Dubuc and Kock module
of K\"{a}hler differentials.
If $\scA$ is a finitely generated $\Cinf$-ring, we will
show that $\FOmega_\scA$ is isomorphic to the 
Moerdijk and Reyes tangent locus \cite{MR}.
If $M$ is a manifold, we will show that there is an
isomorphism of $\Cinf$-rings
\begin{align*}
  \FOmega_{\Cinf(M)} = \Cinf(TM)
\end{align*}
where $TM$ denotes the total 
space of the manifold tangent bundle of $M$.

Dubuc's spectrum functor $\Spec:\Cinfringop\rightarrow\Caff$ is
right adjoint to the global sections functor $\Gamma:\LCRS\rightarrow\Cinfringop$,
but it is not part of an equivalence of categories.
To address this, Joyce introduced the concept of a 
\emph{complete} $\Cinf$-ring \cite{J}. The category $\Cinfring_{\catname{co}}$
of complete $\Cinf$-rings is a full reflective subcategory
of $\Cinfring$ with the property that
\begin{align}
    \Gamma:\Caff\leftrightarrows \Cinfring_{\catname{co}}^{\catname{op}}:\Spec|_{\Cinfring_{\catname{co}}^{\catname{op}}} \label{completeEquiv}
\end{align}
is an adjoint equivalence. 

So, our plan is to show that the tangent structure on $\Cinfring$ restricts
to a tangent structure on $\Cinfring_{\catname{co}}$. 
Doing this will
require us to explicitly characterize the coproducts
of the form $\scA\otimes_\infty W$
where $\scA$ is a $\Cinf$-ring and $W$ is a Weil algebra, and then
to prove that if $\scA$ is a complete $\Cinf$-ring,
then $\scA\otimes_\infty W$ is also a complete $\Cinf$-ring. 
Using the reflector $R_{\catname{co}}$, we will then obtain a dual
structure on $\Cinfring_{\catname{co}}^{\catname{op}}$,
which yields the desired tangent structure on $\Caff$ via
the adjoint equivalence \eqref{completeEquiv}.

\begin{rem}
  A tangent structure on $\Caff$ 
  is described in \cite{AB}*{\S 7.10}, but
  $\Caff$ is mistakenly identified with $\Cinfringop$.
  We obtain the same tangent structure on $\Cinfringop$ 
  as \cite{AB}.
\end{rem}

\subsection{Acknowledgements}
I would like to thank Eugene Lerman for
his mathematical guidance over the past
five years, including his help with this project.
I would also like to thank the Centre of Australian Category
Theory at Macquarie University for using funds from the Scott
Russell Johnson Postgraduate Scholarship, and JS Lemay
for using funds from his AFOSR grant (award number FA9550-24-1-0008)
to support
my visit at Macquarie in August 2026.
Lastly, I'd like to thank JS Lemay, Richard Garner, and
Marcello Lanfranchi for discussions related to this work.

\subsection{AI Usage}
I have used AI to find and fix gaps in mathematical arguments,
typos, and other mistakes.
I would also like to disclose that the proofs of
Lemma \ref{Inclusion of A into A tensor W is a map of Cinf rings}
and Proposition \ref{Proposition AW is complete} were initially 
found by AI. 
I have included an appendix 
at the end of this paper that describes my AI use 
in greater detail.
Any remaining mistakes are my own. 
This document does not contain AI generated writing.
I have used Claude Opus 5.5 since August 2026. 
If you have any questions about my AI use, 
please contact me. I'm happy to provide any extra details. 

\section{Background Regarding \texorpdfstring{$\Cinf$}{C-infinity}-Rings}\label{Cinf rings section}
  We let $\catname{Euc}$ denote the category of Euclidean spaces.
  The objects of $\catname{Euc}$ are the vector spaces
  $\{ \R^n \}_{n\geq 0}$ regarded as smooth manifolds in 
  the canonical way. By convention, $\R^0$ is the one point space.
  All objects of $\catname{Euc}$ are products of the object $\R^1$.
  The maps of $\catname{Euc}$ are maps of smooth manifolds.

  \begin{defn}    
    \label{Defn of a Cinf ring}
    A \emph{$\Cinf$-ring} is a functor 
    $\mf{A}:\catname{Euc}\rightarrow\catname{Set}$
    that preserves finite products.
\end{defn}
  Although we define $\Cinf$-rings as functors, we 
  sometimes work with $\Cinf$-rings by viewing them
  as sets with operations indexed by the set 
  $\sqcup_{n\geq 0} \Cinf(\Rn)$.
  If $\mf{A}:\catname{Euc}\rightarrow\catname{Set}$ is
  a $\Cinf$-ring in the sense of Definition \ref{Defn of a Cinf ring},
  then the corresponding set is $\scA := \mf{A}(\R^1)$.
  The $n$-ary operation corresponding to $f\in\Cinf(\Rn)$
  is
\begin{align*}
    f_\scA:\scA^{\times n}\rightarrow \scA, \quad f_\scA := \mf{A}(\Rn \xrightarrow{f} \R).
\end{align*}
  This definition makes sense because $\mf{A}$ preserves
  finite products, so there is an isomorphism
  $\mf{A}(\Rn) = \scA^{\times n}$ of sets.

\begin{defn}
    \label{Defn of Cinf ring map}
    A \emph{morphism of $\Cinf$-rings} is a natural transformation of functors.
\end{defn}
  Taking the sets and operations perspective, 
  a set map $\varphi:\scA\rightarrow\scB$ is a 
  map of $\Cinf$-rings if for any natural number
  $n$ and any $f\in\Cinf(\Rn)$,
\begin{align*}
  \varphi(f_\scA(a_1, \dots, a_n)) = f_\scB(\varphi(a_1), \dots, \varphi(a_n))
\end{align*}
  for all $a_1, \dots, a_n\in \scA$.
  We denote the category of $\Cinf$-rings and their
  maps by $\Cinfring$. Small limits and colimits in the 
  category of $\Cinf$-rings exist by
  \cite{J}*{Proposition 2.5}. We write $\otimes_\infty$ to denote 
  the coproduct of $\Cinf$-rings, which makes $\Cinfring$ into
  a symmetric monoidal category.

\begin{exam}
    \label{Manifolds are Cinf rings}
    If $M$ is a manifold, then the $\R$-algebra $\Cinf(M)$ of smooth, real-valued 
    functions on $M$ is a $\Cinf$-ring. If $f\in\Cinf(\Rn)$ and $a_1,...,a_n\in \Cinf(M)$,
    the operation corresponding to $f$ in $\Cinf(M)$ is given by
    \begin{align*}
        f_{\Cinf(M)}(a_1,\dots,a_n) := f\circ (a_1,\dots,a_n).
    \end{align*}
    If $\Phi:N\rightarrow M$ is a map of manifolds, then
    the pullback map $\Phi^*:\Cinf(M)\rightarrow\Cinf(N)$
    given by $\Phi^*(a) := a\circ \Phi$ satisfies
    \begin{align*}
      \Phi^*(f_{\Cinf(M)}(a_1, \dots, a_n)) = f \circ (a_1, \dots, a_n) \circ \Phi
         = f_{\Cinf(N)}(\Phi^* a_1, \dots, \Phi^* a_n)
    \end{align*}
    for any $f\in\Cinf(\Rn)$ and any $a_1, \dots, a_n\in\Cinf(M)$.
    It follows that $\Phi^*$ is a map of $\Cinf$-rings.

    This assignment extends to a fully faithful
    (contravariant) functor
    \begin{align*}
      C^\infty(-):\catname{Man}\rightarrow\Cinfringop,
      \quad C^\infty(-)(N\xrightarrow{\Phi} M) := \Cinf(M)\xrightarrow{\Phi^*}\Cinf(N).
    \end{align*}
    Moreover, this functor sends transverse pullbacks of manifolds 
    to pullbacks in $\Cinfringop$. See \cite{MR}*{Theorem 2.8}
    for details along with a proof. 
\end{exam}
\begin{exam}
    \label{Real line is a Cinf ring}
    Suppose $M$ is the one point space $\R^0=\{*\}$, which is a $0$-dimensional
    manifold. 
    Because a smooth function $a:\R^0\rightarrow \R$ can be identified with
    the real number $a(*)$, we can identify $\Cinf(M)$ with the real line $\R$.
    It follows that $\R$ is a $\Cinf$-ring.
    The operation corresponding to $f\in\Cinf(\Rn)$ is given by
    \begin{align*}
        f_\R(a_1,\dots,a_n) := f(a_1,\dots,a_n)
    \end{align*}
    where $a_1,\dots,a_n\in \R$. 
\end{exam}
\begin{rem}
    \label{Real line is initial in Cinfring}
  The real line is the initial object in the category of $\Cinf$-rings \cite{J}*{p.7}.
\end{rem}

  Any $\Cinf$-ring $\scA$ has an underlying $\R$-algebra. 
  Consider the addition, multiplication, and scalar multiplication
  for fixed $r \in \R$
  \begin{align*}
    s(x,y):=x+y, \quad m(x,y):= xy, \quad m_r(x):=r x
  \end{align*}
  in $\catname{Euc}$.
  Applying the functor $\mf{A}$ to each produces the addition,
  multiplication, and scalar multiplication in the underlying 
  $\R$-algebra of $\scA$. The constants in $\scA$ are obtained
  by applying the functor $\mf{A}$ to each $r\in\Cinf(\R^0)$.
  As before, such $r$ can be identified with the constant $r(*)\in\R$.
  We obtain a forgetful functor
\begin{align*}
  U:\Cinfring\rightarrow\catname{CAlg}_\R, \quad U(\scA) := (\R\xrightarrow{u_\scA}\scA)
\end{align*}
  where $u_\scA(r) := (m_r)_\scA(1_\scA)$ denotes the structure map of
  the underlying $\R$-algebra of $\scA$. We introduce the notational shorthand
  $u_\scA(r) =: r\cdot 1_\scA$ to avoid writing the unwieldy expression %
  $(m_r)_\scA(1_\scA)$ going forward.

\begin{lemma}
  \label{Arity zero lemma}
  If $\scA$ is a $\Cinf$-ring, then $r_\scA = u_\scA(r)$
  for any $r\in\R$. 
\end{lemma}
\begin{proof}
  Consider the composite
  \begin{align*}
    \R^0\xrightarrow{1} \R\xrightarrow{m_r} \R, \quad * \mapsto 1 \mapsto r 
  \end{align*}
  which is a map in $\catname{Euc}$.
  Identifying $r$ with the appropriate map of type $\R^0\rightarrow\R$,
  we see that $r = m_r\circ 1$.
  By functoriality of $\scA$,
  \begin{align*}
    r_\scA = (m_r\circ 1)_\scA = (m_r)_\scA \circ 1_\scA
  \end{align*}
  so the claim follows.
\end{proof}
\begin{rem}
  \label{Arity zero remark}
  We stop to emphasize the
  following special case of Lemma \ref{Arity zero lemma},
  which will be useful later when understanding why Weil algebras
  are $\Cinf$-rings.
  If $f\in\Cinf(\Rn)$, then
  \begin{align}
    f_\scA((r_1)_\scA, \dots, (r_n)_\scA) = (f(r_1, \dots, r_n))_\scA
    = f(r_1, \dots, r_n) \cdot 1_\scA
  \end{align}
  for any $r_1, \dots, r_n \in \R$.
\end{rem}

\begin{rem}
We can also view the underlying $\R$-algebra
of a $\Cinf$-ring $\scA$ as a functor that
preserves finite products. Recall the Lawvere
theory of commutative $\R$-algebras $\cT$.
The objects of $\cT$ are $\{\R^n\}_{n\geq 0}$, 
just as in $\catname{Euc}$.
The morphisms $Q:\R^n\rightarrow \R^p$ are
tuples of polynomials $Q:=(q_1,\dots, q_p)$ 
where $q_i\in \R[x_1, \dots, x_n]$, 
which may be regarded as functions.
Composition of morphisms in $\cT$ is composition
of polynomials regarded as functions.
Because polynomial functions on $\R^n$ are always
smooth, we have a morphism of Lawvere theories $\cT
\hookrightarrow \catname{Euc}$.
The underlying $\R$-algebra of $\scA$ is then 
the functor $\mf{A}:\catname{Euc}\rightarrow\catname{Set}$
pulled back along $\cT\hookrightarrow\catname{Euc}$.
\end{rem}

\begin{notation}
  Until now, if we had a $\Cinf$-ring $\mf{A}$ that we wished to view as
  a set with operations, we wrote $\scA$. If we had a
  $\Cinf$-ring $\scA$ viewed as a set with operations
  that we wished to view as a functor, we wrote $\mf{A}$.
  From now on, we will just write $\scA$ to denote a $\Cinf$-ring,
  and leave it implicit whether we mean the functor or the set with operations.
\end{notation}

\begin{defn}
    \label{Definition of ideals in a Cinf ring}
    A subset $I$ of a $\Cinf$-ring $\scA$ is an \emph{ideal}
    if it is an ideal in the underlying $\R$-algebra of $\scA$.
    An ideal $I\subseteq \scA$ is \emph{maximal} if it is
    a maximal ideal in the underlying $\R$-algebra of $\scA$.
\end{defn}

\begin{prop}
    \label{Quotient of a Cinf ring by an ideal}
    Suppose $I$ is an ideal in a $\Cinf$-ring $\scA$. 
    The quotient $\R$-algebra $\scA/I$ is naturally a $\Cinf$-ring, 
    where the operation corresponding to $f\in\Cinf(\Rn)$ is given by
    \begin{align*}
        f_{\scA/I}:(\scA/I)^{\times n}\rightarrow\scA/I, \quad f_{\scA/I}(a_1+I,...,a_n+I) := f_\scA(a_1,...,a_n)+I.
    \end{align*}
\end{prop}
\begin{proof}
    The proof uses the first order version of
    Hadamard's lemma.
    See \cite{MR}*{Proposition 1.2} for details.
\end{proof}

\begin{defn}
    \label{Defn of Cinf module}
    A \emph{module} $\scM$ over a $\Cinf$-ring $\scA$ is a module over the 
    underlying $\R$-algebra of $\scA$.
\end{defn}
\begin{notation}
    Given an $\scA$-module $\scM$, we'll write $\bullet$ if we'd like to 
    be explicit about the $\scA$-action on $\scM$.
\end{notation}
\begin{defn}
    \label{Defn of a Cinf derivation}
    If $\scM$ is a module over a $\Cinf$-ring $\scA$, 
    a \emph{$\Cinf$-derivation (with values in the module $\scM$)} 
    is a map $X:\scA\rightarrow\scM$ of sets such that 
    \begin{align}
        X(f_\scA(a_1,...,a_n)) = \sum_{i=1}^n (\partial_i f)_\scA(a_1,...,a_n) \bullet X(a_i) \label{eq:CinfDerivation}
    \end{align}
    for any natural number $n$, 
    any $f\in\Cinf(\Rn)$, and any $a_1,...,a_n\in\scA$.
\end{defn}
\begin{rem}
    It is not necessary to require that the map $X:\scA\rightarrow\scM$ 
    is $\R$-linear in Definition \ref{Defn of a Cinf derivation} because 
    $\R$-linearity is a consequence of \eqref{eq:CinfDerivation}.
    To see this, one looks at the operations corresponding to the addition
    and scalar multiplication for fixed $r \in\R$ 
    \begin{align*}
      s(x,y):= x+y, \quad m_r(x) := r x,
    \end{align*}
    which are both maps in $\catname{Euc}$.
\end{rem}
\begin{rem}
    If $\upphi:\scA\rightarrow\scB$ is a morphism of $\Cinf$-rings, then $\scB$ admits an $\scA$-module 
    structure. We denote it by
    \begin{align}
        \bullet_\upphi:\scA\times\scB\rightarrow\scB, \quad (a,b)\mapsto \upphi(a)\cdot b \label{eq:Derivation along a map}
    \end{align}
    where $\cdot$ denotes pointwise multiplication in $\scB$.
    When we say that a map $X:\scA\rightarrow\scB$ is a \emph{$\Cinf$-derivation along $\upphi$}, we 
    mean that $X:\scA\rightarrow\scB$ is a $\Cinf$-derivation in the sense of
    Definition \ref{Defn of a Cinf derivation} where $\scB$ has the 
    $\scA$-module structure given by \eqref{eq:Derivation along a map}.
    We also obtain a forgetful functor given by
    \begin{align*}
      U_\scA : \scA/\Cinfring\rightarrow \catname{Mod}_\scA,
      \quad U_\scA(\scA\xrightarrow{\upphi}\scB) := (\scB, \bullet_\upphi)
    \end{align*}
    on objects. 
\end{rem}

\begin{defn}
  \label{Definition of Kahler differentials}
  A \emph{module of K\"{a}hler differentials} over a $\Cinf$-ring $\scA$
  is an $\scA$-module $\Omega_\scA^1$ together with a universal
  $\Cinf$-derivation $d_\scA:\scA\rightarrow\Omega_\scA^1$ with
  the property that if $\scM$ is an $\scA$-module and $X:\scA\rightarrow\scM$
  is a $\Cinf$-derivation, then there exists a unique map 
  $\psi_X:\Omega_\scA^1\rightarrow\scM$ of $\scA$-modules such 
  that $X = \psi_X \circ d_\scA$.
\end{defn}
\begin{rem}
K\"{a}hler differentials over a $\Cinf$-ring are not the same 
as K\"{a}hler differentials over a commutative ring. Typically, 
the module of K\"{a}hler differentials is much smaller in 
the $\Cinf$-ring setting. For instance, if $M$ is a manifold,
then the module of K\"{a}hler differentials over $\Cinf(M)$
is isomorphic to the module of de Rham $1$-forms
$\Omega_{\text{dR}}^1(M)$.
\end{rem}

\begin{defn}
    \label{Defn of R point of a Cinf ring}
    An \emph{$\R$-point} of a $\Cinf$-ring $\scA$ is a map of $\Cinf$-rings 
    $\scA\rightarrow\R$.
\end{defn}

\begin{defn}{\cite{J}*{Definition 2.10}}
    \label{Defn of a local Cinf ring}
    A $\Cinf$-ring $\scA$ is \emph{local} if it has exactly one 
    maximal ideal $\mf{m}$, and furthermore where $\mf{m}$ has
    residue field $\R$.
\end{defn}
\begin{rem}
  A $\Cinf$-ring $\scA$ is local 
  in the sense of Definition \ref{Defn of a local Cinf ring}
  if and only if it has exactly one 
  $\R$-point $x:\scA\rightarrow\R$
  such that if $\mf{m}$ is a maximal 
  ideal in $\scA$, then $\ker x = \mf{m}$.
  Moerdijk and Reyes do not require local $\Cinf$-rings
  to have residue field $\R$. Instead, they use 
  the adjective \emph{pointed} to refer to $\Cinf$-rings
  satisfying our Definition \ref{Defn of a local Cinf ring}.
\end{rem}

  Localizations of $\Cinf$-rings exist by \cite{MR}*{p.23}. %
  We denote the localization of a $\Cinf$-ring $\scA$
  at a subset $S\subseteq \scA$ by $\scA\{ S^{-1} \}$, which 
  comes with a canonical map
  $\pi_S:\scA\rightarrow \scA\{ S^{-1} \}$ of $\Cinf$-rings.
  If $\varphi:\scA\rightarrow\scB$ is a $\Cinf$-ring map
  such that $\varphi(s)$ is invertible in $\scB$ for every
  $s\in S$, there exists a unique $\Cinf$-ring map
  $\widetilde{\varphi}:\scA\{ S^{-1}\}\rightarrow\scB$
  making the diagram 
  \[
  \begin{tikzcd}[column sep=3em, row sep=3em]
    \scA \arrow[r, "\varphi"] \arrow[d, "\pi_S"'] & \scB \\
    \scA\{ S^{-1} \} \arrow[ur, dashed, "\widetilde{\varphi}"'] &
  \end{tikzcd}
  \]
  commute by the universal property of the localization.

\begin{defn}{\cite{J}*{Definition 4.8}}
    \label{Defn of Cinf ringed spaces}
    A \emph{$\Cinf$-ringed space} is a pair $\underline{X} := (X,\scO_X)$ 
    where $X$ is a topological space and $\scO_X$ is a sheaf of 
    $\Cinf$-rings on $X$. 
    A \emph{locally $\Cinf$-ringed space} is a $\Cinf$-ringed
    space such that for all $x\in X$, the stalk $\scO_{X,x}$
    is a local $\Cinf$-ring.
    A \emph{morphism of (locally) $\Cinf$-ringed spaces}
    $\underline{f}=(f, f_\#):(X,\scO_X)\rightarrow (Y, \scO_Y)$
    consists of a map $f:X\rightarrow Y$ of topological 
    spaces and a map of sheaves $f_\#:\scO_Y\rightarrow f_*(\scO_X)$
    on $Y$.
\end{defn}
\begin{rem}
  \label{Map of local Cinf rings is automatically local}
   If $\varphi:\scA\rightarrow\scB$ is a 
   map of $\Cinf$-rings where both $\scA$ and $\scB$
   are local, then $\varphi^{-1}(\mf{m}_\scB) = \mf{m}_\scA$.
   Put otherwise, any morphism between local $\Cinf$-rings
   is a local morphism. For this reason, any morphism between
   $\Cinf$-ringed spaces that are locally $\Cinf$-ringed spaces
   is automatically a morphism of locally $\Cinf$-ringed spaces.
\end{rem}

  Locally $\Cinf$-ringed spaces form a category,
  which we denote by $\LCRS$.
  There is a \emph{global sections} functor defined by
  \begin{align*}
    \Gamma:\LCRS\rightarrow\Cinfringop, \quad
    \Gamma(\underline{X}\xrightarrow{(f,f_\#)} \underline{Y}) :=
    (\scO_Y(Y)\xrightarrow{f_\#}\scO_X(X)).
  \end{align*}
  Dubuc was the first to prove that $\Gamma$ admits a right adjoint
  $\Spec:\Cinfringop\rightarrow\LCRS$, which we refer to as 
  \emph{(Dubuc's) spectrum functor}. As we will soon discuss,
  the Dubuc spectrum is different from the spectrum functor in 
  algebraic geometry over commutative rings.
\begin{defn}
    \label{Defn of affine Cinf scheme}
    An \emph{affine $\Cinf$-scheme} is a locally $\Cinf$-ringed space isomorphic to $\Spec\scA$
    for some $\Cinf$-ring $\scA$.
\end{defn}
\begin{defn}
  The \emph{category of affine $\Cinf$-schemes}
  $\Caff$ is the essential image of the functor 
  $\Spec:\Cinfringop\rightarrow\LCRS$.
\end{defn}
\begin{construction}
  We outline Joyce's construction of the spectrum of 
  a $\Cinf$-ring $\scA$. Let $\cX_\scA$ 
  denote the set of $\R$-points of $\scA$.
  Given any $a\in\scA$, we define the set
  \begin{align*}
    U_a := \{ x\in\cX_\scA \ssep x(a) \neq 0\}.
  \end{align*}
  The collection of sets $\{ U_a \}_{a\in\scA}$ is
  a basis for a topology
  $\scT_\scA$ on $\cX_\scA$. The resulting
  space $(\cX_\scA, \scT_\scA)$ will be the 
  underlying topological space of $\Spec\scA$.

  Given any $\R$-point $x\in\cX_\scA$, we define the set
  \begin{align*}
    \{ x \neq 0 \} := \{ a\in\scA \ssep x(a) \neq 0\}
  \end{align*}
  where $x$ doesn't vanish. Let $\scA_x := \scA\{ \{x\neq 0\}^{-1} \}$ denote
  the localization of $\scA$ at the set $\{ x\neq 0 \}$, and the corresponding
  localization map by $\pi_x:\scA\rightarrow \scA_x$.

  We can now define the structure sheaf of $\Spec\scA$ 
  by an \'{e}tale space construction. We start with the set
  \begin{align*}
    S_\scA := \bigsqcup_{x\in\cX_\scA} \scA_x,
  \end{align*}
  which comes with a surjective map
  \begin{align}
    \omega:S_\scA\rightarrow\cX_\scA, \quad \scA_x\ni s \mapsto x. \label{eq:defnOmega}
  \end{align}
  Each $a\in\scA$ gives rise to a section
  \begin{align}
    \mf{s}_a:\cX_\scA\rightarrow S_\scA, \quad \mf{s}_a(x) := \pi_x(a) \label{eq:defnFrakS}
  \end{align}
  of $\omega$. We can then topologize $S_\scA$ using the basis
  \begin{align*}
    \{ \mf{s}_a(U) \ssep a\in\scA, \enspace U\subseteq \cX_\scA\text{ is open} \}
  \end{align*}
  which makes $\omega$ a local homeomorphism and each $\mf{s}_a$ continuous.
  
  We define the structure sheaf $\scO_\scA$ of $\Spec\scA$ to be 
  the sheaf of continuous sections of $\omega:S_\scA\rightarrow\cX_\scA$.
  The $\Cinf$-ring operations on $\scO_\scA(U)$ are defined pointwise.
  Because the stalk of $\scO_\scA$ at $x$ is isomorphic to $\scA_x$
  \cite{J}*{Lemma 4.18}, 
  $\Spec\scA = (\cX_\scA, \scO_\scA)$ is a locally $\Cinf$-ringed space.
  See \cite{J} or \cite{LV} for the full details.
\end{construction}

Before we proceed, we'll try to motivate why the Dubuc
spectrum excludes maximal ideals whose residue field
is not $\R$, making it smaller than the maximal spectrum
in algebraic geometry over commutative rings.
Suppose $M$ is a smooth manifold, which we assume is 
second-countable and Hausdorff.
Each point $p\in M$ gives rise to 
an evaluation map
\begin{align*}
  \text{ev}_p:\Cinf(M)\rightarrow \R, \quad \text{ev}_p(f):=f(p).
\end{align*}
Milnor's exercise, originally a result of Pursell \cite{P}, tells us that %
\begin{align}
  M\rightarrow\Hom_{\catname{CAlg}_\R}(\Cinf(M), \R), \quad p \mapsto \text{ev}_p \label{eq:milnor}
\end{align}
is a bijection of sets.
A consequence of Proposition \ref{Maps A to F upgrade},
which we state and prove later, is that any $\R$-algebra
map $\Cinf(M)\rightarrow\R$ is a $\Cinf$-ring map. 
Thus,
\begin{align}
  M\rightarrow\cX_{\Cinf(M)}, \quad p\mapsto\text{ev}_p \label{eq:RpointsArePoints}
\end{align}
is a bijection of sets by \eqref{eq:milnor}.

More is true. The assignment
\begin{align*}
  \scO_M:\catname{Open}(M)\rightarrow \Cinfringop, \quad \scO_M(U):=\Cinf(U)
\end{align*}
defines a sheaf of $\Cinf$-rings on $M$.
The resulting locally $\Cinf$-ringed space $\underline{M}:=(M,\scO_M)$
is isomorphic to $\Spec \Cinf(M)$ in the category
$\LCRS$. 
See \cite{J}*{Example 4.10} and \cite{J}*{Example 4.17}
for the full details. We emphasize that the topology $\scT_\scA$ 
on the set of $\R$-points $\cX_\scA$ is Hausdorff,
unlike the Zariski topology in algebraic geometry.

The moral here is that the Dubuc spectrum 
applied to smooth functions on a manifold recovers
that manifold. If it were larger, like the
spectrum functors encountered in algebraic geometry
over commutative rings, it would
have too many points. In particular, 
we wouldn't be able to recover $M$ as a set by looking
at the $\R$-points of $\Spec \Cinf(M)$.
The following example illustrates another reason 
why $\Spec \scA$ excludes maximal ideals whose
residue field is not $\R$.
\begin{exam}
  \label{Why Spec is R points}
Consider the ideal $C_c^\infty(\R)$ of compactly
supported functions in $\Cinf(\R)$.
Zorn's lemma implies that 
$C_c^\infty(\R)\subseteq \mf{m}$
for some maximal ideal $\mf{m}$.
The maximal ideals corresponding to $\R$-points of
$\Cinf(\R)$ are of the form
\begin{align*}
  \mf{m}_p = \ker(\text{ev}_p) = \{ f\in\Cinf(\R) \ssep f(p) = 0 \}
\end{align*}
for $p\in\R$ by \eqref{eq:RpointsArePoints}.
For any such $p\in\R$, we may choose a bump function $g\in C_c^\infty(\R)$
such that $g(p) = 1$, which means that $g\in\mf{m}$ but
$g\notin\mf{m}_p$. Thus, $\mf{m}$ is a maximal ideal that 
does not correspond to a point of $\R$. 

Since all maximal ideals in the quotient $\Cinf$-ring
$\scA := \Cinf(\R) / \Cinf_c(\R)$ lift to such
maximal ideals in $\Cinf(\R)$ containing $\Cinf_c(\R)$,
we also conclude that $\scA$ is an example of a nonzero
$\Cinf$-ring with no $\R$-points.
\end{exam}

The category of affine $\Cinf$-schemes is
a larger category of spaces than one
might initially expect. It contains all
manifolds, manifolds with boundary, and manifolds
with corners.
Unlike algebraic geometry over commutative rings, the
need for projective $\Cinf$-schemes is unclear because
the typical motivating examples like complex projective space
$\mathbb{C}P^n$ are manifolds, and therefore are affine $\Cinf$-schemes.

\subsection{Complete $\Cinf$-rings}
As mentioned in passing earlier, the adjoint functors
\begin{align}
  \Gamma:\Caff \leftrightarrows \Cinfringop: \Spec \label{eq:specGammaAdjunction}
\end{align}
are not part of an equivalence of categories. 
One reason why is that there are nonzero $\Cinf$-rings,
such as the ring $\scA:=\Cinf(\R)/\Cinf_c(\R)$ 
discussed in Example \ref{Why Spec is R points}, whose Dubuc 
spectrum is empty, as they have no $\R$-points.
Such $\Cinf$-rings fail to be \emph{complete}.

Completeness of a $\Cinf$-ring is defined in terms of
counit of the adjunction \eqref{eq:specGammaAdjunction},
which is given by
\begin{align*}
  \varepsilon_\scA:\scA\rightarrow \Gamma\Spec\scA,
  \quad \varepsilon_\scA(a):=\mf{s}_a.
\end{align*}
Here, $\mf{s}_a$ is the map \eqref{eq:defnFrakS}.
\begin{defn}{\cite{J}*{Definition 4.35}}
  \label{Defn complete C infinity ring}
  A $\Cinf$-ring $\scA$ is \emph{complete} if
  the counit $\varepsilon_\scA:
  \scA\rightarrow \Gamma\Spec\scA$ 
  is an isomorphism of $\Cinf$-rings.
\end{defn}
\begin{notation}
  Complete $\Cinf$-rings form a subcategory of $\Cinfring$,
  which we denote by $\Cinfring_{\catname{co}}$.
\end{notation}

\begin{rem}
  To show that a $\Cinf$-ring $\scA$ is complete,
  it is enough to show that $\varepsilon_\scA$
  is a bijection on the underlying sets because
  any bijective $\Cinf$-ring map is an isomorphism
  of $\Cinf$-rings.
\end{rem}

\begin{prop}
    \label{Complete Cinf rings reflective and equivalent to Caff}
    \begin{enumerate}
        \item The inclusion $\iota:\Cinfring_{\catname{co}}\rightarrow\Cinfring$
        admits a left adjoint $R_{\catname{co}}:\Cinfring\rightarrow\Cinfring_{\catname{co}}$,
        so $\Cinfring_{\catname{co}}$ is a full reflective subcategory of $\Cinfring$.
        \item The adjoint functors
        \begin{align*}
            \Gamma:\Caff \leftrightarrows \Cinfring_{\catname{co}}^{\catname{op}} : \Spec|_{\Cinfring_{\catname{co}}^{\catname{op}}}
        \end{align*}
        are an equivalence of categories.
    \end{enumerate}
\end{prop}
\begin{proof}
    Both of these statements are due to Joyce.
    The first statement is \cite{J}*{Theorem 4.36(c)}. 
    The second is \cite{J}*{Theorem 4.36(b)}.
\end{proof}

\begin{defn}
  \label{Defn of germ determined}
  A $\Cinf$-ring $\scA$ is \emph{germ determined}
  if $\varepsilon_\scA:\scA\rightarrow\Gamma\Spec\scA$
  is an injective map of $\Cinf$-rings.
\end{defn}
\begin{rem}
  Definition \ref{Defn of germ determined} is not the standard
  way to define germ determined $\Cinf$-rings. By \cite{LV}*{Lemma A.24}, 
  it is equivalent to the standard definition
  that is found in \cite{MR}*{p.44}.
\end{rem}

\begin{defn}{\cite{MR}*{p.24}}
    \label{Defn of finitely generated}
    A $\Cinf$-ring $\scA$ is \emph{finitely generated} if there exists a surjective 
    $\Cinf$-ring map $\Cinf(\Rn)\rightarrow\scA$. 
\end{defn}
\begin{rem}
  Equivalently, a $\Cinf$-ring $\scA$ is finitely generated if 
  there is a $\Cinf$-ring isomorphism $\scA=\Cinf(\Rn)/I$,
  i.e. a \emph{presentation}, for some ideal $I\subseteq\Cinf(\Rn)$. 
\end{rem}
\begin{defn}
  \label{Defn of finitely presented}
  A $\Cinf$-ring $\scA$ is \emph{finitely presented} if it admits
  a presentation $\scA = \Cinf(\Rn)/I$ for some finitely generated
  ideal $I\subseteq\Cinf(\Rn)$.
\end{defn}
\begin{exam}
  If $M$ is a manifold, then the $\Cinf$-ring
  $\Cinf(M)$ of Example \ref{Manifolds are Cinf rings} is 
  finitely presented.
\end{exam}
\begin{rem} %
  Not all finitely generated $\Cinf$-rings are finitely presented,
  as we will see in Example \ref{Example of fair but not fp}.
\end{rem}

\begin{defn}{\cite{J}*{pp.11-12}}
    \label{Defn of fair}
    A $\Cinf$-ring $\scA$ is \emph{fair} if it is finitely generated 
    and germ determined.
\end{defn}
\begin{rem}
  Fair $\Cinf$-rings are always complete \cite{J}*{Theorem 4.22(a)}. 
\end{rem}
\begin{exam}
  \label{Example of fair but not fp}
    Finitely presented $\Cinf$-rings are fair by \cite{MR}*{Corollary 4.9}.
    If $M$ is a manifold with corners and $\partial M \neq \emptyset$, 
    then the ring of smooth functions $\Cinf(M)$ on $M$ is an example
    of a fair $\Cinf$-ring that is not finitely presented \cite{J}*{Proposition 3.1b}.
\end{exam}

\section{Background Regarding Tangent Category Theory}\label{Tangent cat section}

\begin{defn}
  \label{Tangent structure definition}
  A \emph{tangent structure} $\T$ on a category $\cM$ consists
  of a functor $T:\cM\rightarrow\cM$ together with natural
  transformations
  \begin{align*}
    p:T\Rightarrow\id_\cM,\quad z:\id_\cM\Rightarrow T,\quad s:T^{(2)}\Rightarrow T,\quad
    \ell:T\Rightarrow T^2,\quad c:T^2\Rightarrow T^2
  \end{align*}
  called the \emph{projection}, \emph{zero section}, \emph{sum},
  \emph{vertical lift}, and \emph{canonical flip} respectively.
  This data is subject to a number of axioms inspired by the tangent bundle 
  functor for smooth manifolds. See \cite{CC} for details, as we will only
  discuss the axioms involving limits, and not the ones that simply
  require commutativity of some diagram.
  
  We write $T^{(n)}$ to denote the $n$-fold pullback
  of $p$ along itself. We assume that such pullbacks exist, and 
  that they are preserved by any iterate of the functor $T$.
  Additionally, we require that the diagram
\begin{equation}\label{eq:vlift}
\begin{tikzcd}[column sep=2.5em]
  T^{(2)} \arrow[r, "v"] &
  T^2 \arrow[r, shift left, "Tp"]
      \arrow[r, shift right, "z\circ p\circ Tp"'] &[2em]
  T
\end{tikzcd}
\end{equation}
  is a pointwise equalizer, where $v:= (Ts)\circ(\ell\times_T z T)$.
  We refer to this condition
  as the \emph{universality of the vertical lift}.
  The diagram \eqref{eq:vlift} and the pullbacks
  $T^{(n)}$ are collectively referred to as the \emph{tangent limits}, 
  and the pair $(\cM, \T)$ is called a \emph{tangent category}.
\end{defn}

  There are many equivalent ways to formulate
  Definition \ref{Tangent structure definition}, especially
  when writing down the universality of the vertical 
  lift. For instance, it is expressed in \cite{LL} as a pullback
  diagram. We do not write out the complete list of 
  axioms satisfied by the natural transformations 
  in the tangent structure because we don't use them
  in this paper. As we will soon discuss, we
  exclusively use Leung's \cite{L} characterization
  of tangent structures as a certain type of monoidal functor.

\begin{exam}
  \label{Category of manifolds example, rewritten}
  The category of smooth manifolds together with the 
  manifold tangent bundle functor $T:\catname{Man}\rightarrow\catname{Man}$
  is the canonical example of a tangent category.
  We will write down the natural transformations of 
  the tangent structure, and describe some of their 
  properties. 
  Instead of exhaustively describing such properties, 
  we will focus on
  only the most important features that are axiomatized by
  Definition \ref{Tangent structure definition}.
  In local coordinates on $TM$, the projection, zero section, 
  and sum are given by
  \begin{itemize}
    \item $p_M : TM\rightarrow M, \quad p_M(x,v) := x$
    \item $z_M : M\rightarrow TM, \quad z_M(x) := (x,0)$
    \item $s_M : T^{(2)}M \rightarrow TM, \quad s_M((x,v_1), (x,v_2)) := (x, v_1 + v_2)$
  \end{itemize}
  respectively.

  The vertical lift and canonical flip are easier to understand
  viewing elements of $TM$ as equivalence classes of curves, 
  and elements of $T^2M$ as equivalence classes of
  two-parameter families $\sigma(t,s)$ up to first 
  order in $t$ and $s$ separately.  
  The vertical lift is given by
  \begin{align*}
    \ell_M:TM\rightarrow T^2 M, \quad [\gamma] \mapsto [(t,s)\mapsto \gamma(st)].
  \end{align*}
  Equivalently, we could define
  \begin{align*}
    \ell_M(v) := \frac{d}{ds}\big|_{s=0} (s v)
  \end{align*}
  for $v\in T_x M$. That is, 
  $\ell_M(v)$ is the velocity at $s=0$ of the curve
  \begin{align*}
    \R \rightarrow TM, \quad s \mapsto sv.
  \end{align*}
  The adjective \say{vertical} is used here because
  this curve only moves inside the fiber $T_x M \subseteq TM$,
  and also because $\ell_M$ can be used together with the rest
  of the tangent structure maps above to identify $T^{(2)}M$ 
  with the vertical bundle $VTM:=\ker {Tp_M}$.
  The diagram \eqref{eq:vlift} axiomatizes this in an
  arbitrary category.
  
  The canonical flip is given by
  \begin{align*}
    c_M:T^2 M\rightarrow T^2 M, \quad [\sigma] \mapsto [(t,s) \mapsto \sigma(s,t)].
  \end{align*}
  The second tangent bundle $T^2M$ is a vector bundle in 
  two ways, via $p_{TM}$ and via $Tp_M$.
  The canonical flip interchanges these
  vector bundle structures, namely, it is an isomorphism 
\[
\begin{tikzcd}[column sep=small]
  T^2M \arrow[rr, "c_M"] \arrow[dr, "p_{TM}"'] & & T^2M \arrow[dl, "Tp_M"] \\
  & TM &
\end{tikzcd}
\]
  of vector bundles over $TM$. Furthermore, $c_M\circ c_M = \id_{T^2 M}$.
  That is, $c_M$ is its own inverse.
\end{exam}

\begin{defn}{\cite{LL}*{Definition 2.9}}
    \label{Defn of representable t str}
    A tangent structure $\T$ on a category $\cM$ is \emph{representable} 
    if for each natural number $n\geq 1$,
    the functor $T^{(n)}:\cM\rightarrow\cM$ is naturally isomorphic 
    to exponentiation $(-)^{D_n}:\cM\rightarrow\cM$ by some object 
    $D_n$ of $\cM$. 
\end{defn}
\begin{rem}
  When we say that $(\cM,\T)$ is a \emph{representable
  tangent category}, this just means that the tangent
  structure $\T$ is representable in the sense of 
  Definition \ref{Defn of representable t str}.
\end{rem}
  If $\T$ is a representable tangent structure on a category
  $\cM$, we may think of the object $D:=D_1$ such that
  $T:\cM\rightarrow\cM$ is naturally isomorphic to $(-)^D$
  as a free-standing tangent vector. In this situation,
  the tangent bundle $TM=M^D$ of an object $M$ may
  be thought of as the space of maps $D\rightarrow M$ from the 
  free-standing tangent vector into $M$, just as we may view $M$ 
  as the space of maps $1\rightarrow M$ from the one-point 
  space (or more precisely, the terminal object) into $M$. 

\begin{exam}
  The category of smooth manifolds is an example of a 
  tangent category that is not representable.
  However, the category of manifolds may be embedded
  into a representable tangent category.
  Manifolds embed into the category of affine $\Cinf$-schemes
  with the tangent structure of Theorem \ref{Caff fg admits a tangent structure}.
  Manifolds also embed into any 
  well-adapted model of synthetic differential geometry
  (e.g. the Dubuc topos, the Cahiers topos),
  which have more structure than a representable tangent category.
  More generally, a result of Garner tells us that any tangent 
  category $(\cM,\T)$ embeds into a representable tangent 
  category \cite{Ga}.
  Garner's embedding when applied to the category of manifolds
  is distinct from the aforementioned embeddings
  of manifolds into a representable tangent category. %
\end{exam}

\subsection{Weil algebras and Leung's theorem}
Weil algebras are of interest to us for two primary reasons.
Theorem \ref{Leungs theorem}, an important result in tangent 
category theory due to Leung, tells us that
specifying a tangent structure in the sense of Definition 
\ref{Tangent structure definition} is equivalent to specifying a 
certain type of monoidal functor out of a category of Weil algebras. 
Constructing such a functor is sometimes much easier
than checking each axiom in Definition \ref{Tangent structure
definition} manually to construct tangent structures.
In the theory of $\Cinf$-rings and synthetic differential geometry,
Weil algebras over the field $\R$ are used to
describe nilpotent infinitesimal neighborhoods of a point. 
This is useful when constructing \emph{Weil prolongations} 
of a manifold as in \cite{NO}, which generalize the manifold
tangent bundle. Weil algebras are also used to construct 
well-adapted models of synthetic differential geometry.

Throughout the following discussion, we work over
the field $k:=\R$. The tangent category literature 
often allows $k$ to be an arbitrary field, or 
even the ring $\Z$ or rig $\N$ if one wants the highest
level of generality. For our purposes, $k:=\R$ 
is sufficiently general and is necessary
for a Weil algebra to admit a unique $\Cinf$-ring
structure determined by the $\R$-algebra structure.

\begin{defn}{\cite{L}*{p.290}}
    \label{Defn of Weil algebra}
    A \emph{Weil algebra} is an augmented $\R$-algebra
    $\epsilon_W:W\rightarrow \R$ such that $W$ is finite 
    dimensional as an $\R$-vector space and all elements 
    of the unique maximal ideal $\mf{m}:=\ker\epsilon_W$
    are nilpotent.
\end{defn}
\begin{rem}
  \label{Defns of Weil alg are equivalent}
  The above definition is equivalent to \cite{MR}*{Definition 3.13}.
  If we start with Definition \ref{Defn of Weil algebra},
  we have a short exact sequence of $\R$-vector
  spaces
  \begin{align*}
    0\rightarrow \mf{m} \hookrightarrow W \xrightarrow{\epsilon_W} \R \rightarrow 0.
  \end{align*}
  The unique $\R$-algebra map $u_W:\R\rightarrow W$ is a splitting
  of this exact sequence, which yields a canonical isomorphism 
  $W=\R\oplus\mf{m}$ of $\R$-vector spaces. 
  
  If we start with the definition in Moerdijk and Reyes,
  \cite{MR}*{Corollary 3.16}
  implies that the ideal $\mf{m}$ is nilpotent.
  The augmentation map is the $\R$-algebra quotient map
  $W\rightarrow W/\mf{m}$. It follows that Leung's definition
  of Weil algebra in the special case $k:=\R$ agrees
  with the definition of Weil algebra in Moerdijk and Reyes.
\end{rem}

\begin{defn}
  \label{Order of a Weil algebra}
  If $W$ is a Weil algebra with unique maximal ideal 
  $\mf{m}$, the \emph{order} of $W$ is the smallest
  natural number $k$ such that $\mf{m}^{k+1}=0$.
\end{defn}
\begin{rem}
  The order of a Weil algebra always exists because
  the ideal $\mf{m}$ is nilpotent, as mentioned in
  Remark \ref{Defns of Weil alg are equivalent}.
\end{rem}

\begin{defn}
    \label{Defn of Weil algebra morphism}
    A \emph{morphism of Weil algebras} is an $\R$-algebra 
    map $\varphi:W\rightarrow U$.
\end{defn}
\begin{rem}
    In the tangent category literature, a morphism of Weil algebras is 
    defined as a morphism $\varphi:W\rightarrow U$ compatible with the 
    augmentations, meaning that the diagram
\[    
    \begin{tikzcd}
    W \arrow[rr, "\varphi"] \arrow[dr, "\epsilon_W"'] & & U \arrow[dl, "\epsilon_U"] \\
                                       & \R &
    \end{tikzcd}
\]
    commutes. Compatibility with the augmentation maps
    is automatic when $k$ is a field, so we don't include it
    in our definition as we assume $k:=\R$.
\end{rem}

\begin{notation}
Weil algebras and their morphisms form a category, 
which we denote by $\catname{Weil}$.
\end{notation}

\begin{prop}
    Finite products and finite coproducts exist in the category
    of Weil algebras. 
\end{prop}
\begin{proof}
  The coproduct in the category of Weil algebras is given by 
  the $\R$-algebra tensor product 
  $\otimes_\R$. 
  The product of Weil algebras $W$ and $U$ is the pullback 
\[
    \begin{tikzcd}
        W \times_\R U \arrow[d, "\pi_1"'] \arrow[r, "\pi_2"] \arrow[dr, phantom, "\lrcorner", very near start] & U \arrow[d, "\epsilon_U"] \\
        W \arrow[r, "\epsilon_W"'] & \R
    \end{tikzcd}
\]
  formed in the category of $\R$-algebras.
  See \cite{L} for complete details.
\end{proof}

\begin{notation}
For a Weil algebra $W$, 
we write $W^{\otimes n}$ and $W^{\times n}$ for the 
$n$-fold tensor product and $n$-fold product of 
$W$ respectively.
Note that the $n$-fold product 
$W^{\times n}$ is formed in the category of Weil algebras,
so it is different from what one would get by forming
it in the category of $\R$-algebras. 
\end{notation}

\begin{notation}
Throughout this paper, we will let 
\begin{align*}
  \Dual := \{a+b\epsilon \ssep a,b\in\R, \epsilon^2 = 0 \}
\end{align*}
denote the \emph{Weil algebra of dual numbers}.
Put otherwise, $\Dual = \R[x]/(x^2)$ where $\epsilon$
denotes the equivalence class of $x$.
\end{notation}
\begin{defn}{\cite{L}*{p.296}}
    \label{Definition of Weil one}
    The category $\catname{Weil}_1$ is defined as follows:
    \begin{itemize}
        \item Objects are the closure of the set 
              $\{ \Dual^{\times n} \}_{n\in\N}$ under finite 
              applications of $\otimes_\R$.
        \item Morphisms are morphisms of Weil algebras.
    \end{itemize}
\end{defn}

\begin{rem}
  Observe that both $\catname{Weil}$ and $\catname{Weil}_1$
  are monoidal categories with respect to the coproduct
  $\otimes_\R$, and that the inclusion
  \begin{align*}
    (\catname{Weil}_1, \otimes_\R) \hookrightarrow (\catname{Weil},\otimes_\R)
  \end{align*}
  is a strong monoidal functor.
\end{rem}

\begin{defn}{\cite{L}*{p.294}}
    \label{Definition of foundational pullbacks}
    Let $W_1, W_2, U$ be Weil algebras. Pullback squares formed 
    in the category of $\R$-algebras of the form
\[
    \begin{tikzcd}
        U\otimes(W_1\times W_2) \arrow[d, "\id_U \otimes\pi_2"'] \arrow[r, "\id_U\otimes\pi_1"] \arrow[dr, phantom, "\lrcorner", very near start] & U\otimes W_1 \arrow[d, "\id_U\otimes \epsilon_{W_1}"] \\
        U\otimes W_2 \arrow[r, "\id_U\otimes \epsilon_{W_2}"'] & U
    \end{tikzcd}
\]
    are called \emph{foundational pullbacks}.
\end{defn}

Consider the following diagram 
\begin{equation}\label{eq:dualIsTangentoid}
\begin{tikzcd}[column sep=3em, row sep=2.8em]
  & \Dual^{\otimes 2} \arrow[loop right, "c_\epsilon"] \\
  \Dual^{\times 2} \arrow[r, "s_\epsilon"] &
  \Dual \arrow[u, "\ell_\epsilon"] \arrow[d, bend left=35, "p_\epsilon"] \\
  & \R. \arrow[u, bend left=35, "z_\epsilon"]
\end{tikzcd}
\end{equation}
in $\catname{Weil}_1$. Here, 
\begin{align*}
  \Dual^{\otimes 2} = \R[\epsilon_1, \epsilon_2]/(\epsilon_1^2, \epsilon_2^2),
  \quad
  \Dual^{\times 2}  = \R[\epsilon_1, \epsilon_2]/(\epsilon_1^2, \epsilon_1 \epsilon_2, \epsilon_2^2),
\end{align*}
$z_\epsilon$ denotes the unit map of the algebra $\Dual$,
and the rest of the morphisms above are defined by the
equations
\begin{align*}
  p_\epsilon(\epsilon) &= 0, &
  s_\epsilon(\epsilon_1) &= s_\epsilon(\epsilon_2) = \epsilon, &
  \ell_\epsilon(\epsilon) &= \epsilon_1\epsilon_2, &
  c_\epsilon(\epsilon_1) &= \epsilon_2, \quad c_\epsilon(\epsilon_2) = \epsilon_1.
\end{align*}

\begin{defn}{\cite{L}*{p.336}}
    \label{Defn of Leung functor} 
    A \emph{Leung functor with values in a monoidal category $(\cM, \otimes_\cM)$} 
    is a strong monoidal functor
    \begin{align*}
        L:(\catname{Weil}_1, \otimes_\R)\rightarrow (\cM, \otimes_\cM)
    \end{align*}
    such that
    \begin{enumerate}
        \item $L$ preserves all foundational pullbacks in $\catname{Weil}_1$.
        \item $L$ preserves the equalizer diagram
\begin{equation}\label{eq:vlLeungEqualizer}
\begin{tikzcd}[column sep=2.5em]
    \Dual^{\times 2} \arrow[r, "v"] & \Dual^{\otimes 2} \arrow[r, shift left, "\id_{\Dual} \otimes p_\epsilon"] \arrow[r, shift right, "z_\epsilon \circ (p_\epsilon \otimes p_\epsilon)"'] &[3em] \Dual
\end{tikzcd}
\end{equation}
    where $v$ is defined by $v(\epsilon_1) = \epsilon_1 \epsilon_2$
    and $v(\epsilon_2) = \epsilon_2$. See \cite{L}*{p.296} for 
    further details, including an explanation of the map $v$.
    \end{enumerate}
    We refer to the limit diagrams $(1)$ and $(2)$ 
    collectively as \emph{Leung limits}.
\end{defn}

  The terminology in Definition \ref{Defn of Leung functor} is not standard.
  Leung calls such functors \emph{tangent structures internal to $\cM$}
  when he defines the concept \cite{L}. 
  Because this terminology is very similar to \emph{tangent structures on $\cM$} 
  in the sense of Definition \ref{Tangent structure definition}, we introduce 
  the phrase \emph{Leung functors with values in $\cM$}.
  Similarly, we 
  introduce the phrase \emph{Leung limits} so we can concisely refer to the
  limits described in Definition \ref{Defn of Leung functor}.

\begin{thm}{\cite{L}*{pp.334-335}}
    \label{Leungs theorem}
    Tangent structures on $\cM$ in the sense of Definition
    \ref{Tangent structure definition}
    correspond bijectively to Leung functors with values 
    in $(\End(\cM), \circ)$.
\end{thm}
\begin{proof}
    Suppose $L:(\catname{Weil}_1, \otimes_\R)\rightarrow (\End(\cM), \circ)$ 
    is a Leung functor. Applying $L$ to the diagram \eqref{eq:dualIsTangentoid}
    produces a tangent structure  
    \begin{align*}
        \T := \bigl(L (\R[\epsilon]), L p_\epsilon, L z_\epsilon, L s_\epsilon, L \ell_\epsilon, L c_\epsilon\bigr)
    \end{align*}
    on $\cM$. 
    The relevant diagrams commute in $\End(\cM)$ because $L$ is a strong
    monoidal functor and the corresponding diagrams in $\catname{Weil}_1$
    commute. 
    Roughly speaking, we require $L$ to preserve the Leung limits
    to ensure that the tangent limits satisfy the requirements of
    Definition \ref{Tangent structure definition}. Preservation of the
    foundational pullbacks ensures that the pullbacks $T^{(n)} M$
    exist, are preserved by iterates of $T$, and that tangent
    vector addition makes sense. Preservation of the equalizer diagram
    \eqref{eq:vlLeungEqualizer} ensures universality of the 
    vertical lift. See \cite{L}*{pp.334-335} for the details along
    with the other (and more difficult) direction of the correspondence.
\end{proof}

\begin{prop}{\cite{LL}*{Theorem 3.9 and Proposition 3.6}}
  \label{Leung functors w values in M are tangent strs coming from tangentoids}
  Tangent structures on a monoidal category $(\cM, \otimes_\cM)$ 
  whose tangent bundle functor is of the form
  $D \otimes_\cM -:\cM\rightarrow \cM$ for a fixed
  object $D$ of $\cM$ correspond bijectively to 
  Leung functors with values in $(\cM, \otimes_\cM)$.
\end{prop}
\begin{proof}
  Suppose $L:(\catname{Weil}_1, \otimes_\R)\rightarrow (\cM, \otimes_\cM)$
  is a Leung functor. Consider the functor given on objects by
  \begin{align*}
    F:(\cM, \otimes_\cM)\rightarrow (\End(\cM), \circ), 
    \quad A \mapsto (\cM\xrightarrow{A \otimes_\cM -} \cM).
  \end{align*}
  The composite
  \begin{align*}
    (\catname{Weil}_1, \otimes_\R) \xrightarrow{L} (\cM, \otimes_\cM)
    \xrightarrow{F} (\End(\cM), \circ)
  \end{align*}
  is a Leung functor that corresponds to a tangent structure on $\cM$
  whose tangent bundle functor is of the form $D\otimes_\cM -:\cM\rightarrow\cM$
  for the fixed object $D:= L(\Dual)$ of $\cM$.

  Such an object $D$ together with the structure maps given by 
  applying $L$ to the diagram \eqref{eq:dualIsTangentoid} 
  is called a \emph{tangentoid}, which is a concept originally due to 
  Lanfranchi and Lemay. See \cite{LL}*{Theorem 3.9 and Proposition 3.6} for
  details, along with the other direction
  of the correspondence.
\end{proof}

\section{A Tangent Structure on \texorpdfstring{$\Cinfring$}{C-infinity ring}}

The goal of this section is to show that the inclusion
$\iota:(\catname{Weil}_1, \otimes_\R)\rightarrow (\Cinfring, \otimes_\infty)$
is a Leung functor, which will imply that $\Cinfring$ admits
a tangent structure.
It will be necessary first to explain why
Weil algebras have a canonical $\Cinf$-ring
structure and prove some propositions
about maps, limits, and colimits of Weil algebras when viewed
as $\Cinf$-rings. Variants of Hadamard's lemma
are the primary ingredient we'll need to make these 
arguments, so we'll start there.

\begin{notation}
    \label{Multi index notation}
    We will use the standard notational conventions for 
    multi-indices $\alpha:=(\alpha_1,\dots,\alpha_n)$.
    In particular, this means
    \begin{align*}
      |\alpha|:=\sum_{i=1}^n \alpha_i,    \quad
      \alpha! :=\prod_{i=1}^n \alpha_i !, \quad  
      \frac{\partial^{|\alpha|}}{\partial x^{\alpha}} := \frac{\partial^{|\alpha|}}{\partial x_1^{\alpha_1} \dots \partial x_n^{\alpha_n}}.
    \end{align*}
    If $a:=(a_1, \dots, a_n)$ and $b:=(b_1, \dots, b_n)$ 
    are elements of the $n$-fold product $\scA^{\times n}$ of a $\Cinf$-ring
    $\scA$, we will write
    \begin{align*}
      (a - b)^\alpha := \prod_{i=1}^n (a_i - b_i)^{\alpha_i}.
    \end{align*}
    In the special case where $x,y\in \R^n$, this means 
    $(x-y)^\alpha = \prod_{i=1}^n (x_i - y_i)^{\alpha_i}$.
\end{notation}

\begin{lemma}
  \label{Hadamard in a Cinf ring}
  If $\scA$ is a $\Cinf$-ring, $f\in\Cinf(\Rn)$ is a smooth function,
  and $k$ is a natural number, then there exist smooth functions
  $g_\alpha\in\Cinf(\R^{2n})$ such that
  \begin{align}
    f_\scA(a) = \sum_{|\alpha| \leq k} \frac{1}{\alpha!} (\partial^\alpha f)_\scA(b) \cdot (a-b)^\alpha
       + \sum_{|\alpha| = k+1} (g_\alpha)_\scA(a,b)\cdot(a-b)^\alpha
  \end{align}
  for any $a_1, \dots, a_n, b_1, \dots, b_n\in\scA$ where we are using
  the shorthand $a:=(a_1,\dots, a_n)$ and $b:=(b_1,\dots, b_n)$.
\end{lemma}
\begin{proof}
  The $k$-th order Hadamard lemma produces the smooth functions
  $g_\alpha \in \Cinf(\R^{2n})$ such that
\begin{align}
    f(x) = \sum_{|\alpha| \leq k} \frac{1}{\alpha !} (\partial^\alpha f)(y)(x-y)^\alpha 
       + \sum_{|\alpha| = k+1} g_\alpha(x,y)(x-y)^\alpha \label{eq:kthHadamardEuc}
\end{align}
  for any $x,y\in\Rn$. The claim follows from
  applying the functor $\scA$ to equation \eqref{eq:kthHadamardEuc}.
\end{proof}

\begin{lemma}
  \label{Hadamard in a Cinf ring nilpotent}
  Suppose that $\scA$ is a $\Cinf$-ring, $f\in\Cinf(\Rn)$ is a smooth function,
  and $I\subseteq \scA$ is an ideal such that $I^{k+1}=0$. 
  Then,  
  \begin{align}
    f_\scA(a_1+N_1, \dots, a_n + N_n) = \sum_{|\alpha| \leq k} \frac{1}{\alpha !} (\partial^\alpha f)_\scA(a_1,\dots, a_n) \cdot N^\alpha
  \end{align}
  for any $a_1, \dots, a_n\in \scA$ and any $N_1, \dots, N_n\in I$.
\end{lemma}
\begin{proof}
  This is just Lemma \ref{Hadamard in a Cinf ring} 
  applied to the elements $a_1+N_1, \dots, a_n + N_n, a_1, \dots, a_n\in \scA$.
\end{proof}

Part of Proposition \ref{C infinity operations in a Weil algebra} 
is in the literature. What is new, to the best of the author's knowledge,
is the description of the $\Cinf$-operations on a Weil algebra in terms 
of the canonical splitting $W=\R\oplus\mf{m}$ and 
the fact that these operations are completely
determined by the $\R$-algebra structure on $W$. 
Moerdijk and Reyes prove that any Weil algebra $W$
is a finitely presented $\Cinf$-ring \cite{MR}*{Corollary 3.18}.
They describe the $\Cinf$-ring operations
on $W$ in two ways: by choosing a presentation of $W$ as a 
quotient of a ring of jets, or by choosing a presentation
of $W$ as a quotient of 
$\Cinf_0(\Rn)$ \cite{MR}*{Theorem 3.17}.
\begin{prop} 
  \label{C infinity operations in a Weil algebra}
  Suppose $W=\R\oplus\mathfrak{m}$ is a Weil algebra of order $k$.
  Then, $W$ is a $\Cinf$-ring, and the
  operation corresponding to $f\in\Cinf(\Rn)$
  in $W$ is given by
  \begin{align}
    f_W(w_1,\dots, w_n) = \sum_{|\alpha| \leq k} \frac{1}{\alpha !} (\partial^\alpha f)(a_1,\dots,a_n) \cdot N^\alpha. \label{eq:cinfOpsW}
  \end{align}
  Here, $a_i\in \R$, $N_i\in\mathfrak{m}$ and $w_i:=u_W(a_i) + N_i\in W$.
  Because the right hand side of \eqref{eq:cinfOpsW}
  only depends on the $\R$-algebra structure on $W$, it follows that
  the $\R$-algebra structure on $W$ completely determines
  the $\Cinf$-ring structure on $W$.
\end{prop}
\begin{proof}
  We take for granted that Weil algebras
  are $\Cinf$-rings \cite{MR}*{Corollary 3.18}. So we can use
  Lemma \ref{Hadamard in a Cinf ring nilpotent}, which
  produces
  \begin{align*}
    f_W(w_1,\dots, w_n) = \sum_{|\alpha| \leq k} \frac{1}{\alpha!}(\partial^\alpha f)_W(u_W(a_1),\dots , u_W(a_n)) \cdot N^\alpha. 
  \end{align*}
  By Remark \ref{Arity zero remark} and then using that $1_W$ is 
  the multiplicative unit in $W$, we have
  \begin{align*}
    (\partial^\alpha f)_W(u_W(a_1), \dots, u_W(a_n))
    = (\partial^\alpha f)(a_1,\dots, a_n) \cdot 1_W 
    = (\partial^\alpha f)(a_1,\dots, a_n)
  \end{align*}
  which establishes formula \eqref{eq:cinfOpsW}.
\end{proof}

It is shown in Moerdijk and Reyes
that if $\scB$ is a $\Cinf$-ring and $W$ is a Weil 
algebra, then any $\R$-algebra map $W\rightarrow\scB$ 
is automatically a $\Cinf$-ring map \cite{MR}*{Corollary 3.19}.
Proposition \ref{Maps out of subring plus a nilpotent ideal upgrade}
slightly generalizes this result,
and our approach avoids writing $\scA$ as
a colimit of finitely generated $\Cinf$-rings. 
We will use this added 
generality when proving Theorem 
\ref{Coproduct of A and W in Cinfring}.

\begin{prop}
  \label{Maps out of subring plus a nilpotent ideal upgrade}
  Suppose that $\scA$ is a $\Cinf$-ring, $I\subseteq\scA$ is
  an ideal such that $I^{k+1}=0$, and $\scA_0\subseteq\scA$ is
  a $\Cinf$-subring such that there is
  an isomorphism $\scA=\scA_0 \oplus I$ 
  of $\R$-vector spaces. If $\scB$ is a $\Cinf$-ring 
  and $\varphi:\scA\rightarrow\scB$ is an $\R$-algebra
  map whose restriction to $\scA_0$ is a map
  of $\Cinf$-rings, then $\varphi:\scA\rightarrow\scB$ 
  is a map of $\Cinf$-rings.
\end{prop}
\begin{proof}
  Using the isomorphism $\scA = \scA_0 \oplus I$ on
  the underlying $\R$-vector spaces,
  we can write any $a_i\in \scA$ uniquely as $a_i = x_i + N_i$
  where $x_i\in\scA_0$ and $N_i\in I$. 
  Let $a_i\in\scA$ and $f\in \Cinf(\Rn)$.
  Applying Lemma \ref{Hadamard in a Cinf ring nilpotent} to
  the ideal $I\subseteq \scA$,
  \begin{align*}
    f_\scA(a_1,\dots,a_n) = \sum_{|\alpha|\leq k} 
       \frac{1}{\alpha!} (\partial^\alpha f)_{\scA}(x_1,
       \dots, x_n) \cdot N^\alpha.
  \end{align*}
  Since $\scA_0$ is a $\Cinf$-subring of $\scA$,
  we have $(\partial^\alpha f)_\scA(x) = (\partial^\alpha f)_{\scA_0}(x)$.
  Note that we are suppressing the inclusion map 
  $\scA_0\hookrightarrow \scA$ here.
  Because $\varphi$ is an $\R$-algebra map
  that restricts to a $\Cinf$-ring map on $\scA_0$,
  \begin{align}
    \varphi(f_\scA(a_1, \dots, a_n)) = \sum_{|\alpha|\leq k} 
       \frac{1}{\alpha!} (\partial^\alpha f)_{\scB}(\varphi(x_1),
       \dots, \varphi(x_n)) \cdot \varphi(N)^\alpha. \label{eq:theQuantityVarphiFA}
  \end{align}

  On the other hand, we consider the ideal $J:=\varphi(I)\scB$. 
  Since $I^{k+1} = 0$, we have $J^{k+1}=0$.
  Because $\varphi(a_i) = \varphi(x_i) + \varphi(N_i)$ and 
  $\varphi(N_i)\in J$, applying Lemma \ref{Hadamard in a Cinf ring nilpotent} 
  to the ideal $J$ in the $\Cinf$-ring $\scB$ tells us that
  $f_\scB(\varphi(a_1), \dots, \varphi(a_n))$
  is precisely the expression \eqref{eq:theQuantityVarphiFA}.
  Hence $\varphi$ is a map of $\Cinf$-rings.
\end{proof}
\begin{rem}
  We can now rederive the fact that any
  $\R$-algebra map $\varphi:W\rightarrow\scB$ is
  a $\Cinf$-ring map for a Weil algebra $W=\R\oplus\mf{m}$.
  Say $W$ has order $k$, so $\mf{m}^{k+1} = 0$.
  All we have to do now is to check that $W_0:=\R$
  is a $\Cinf$-subring of $W$ and that $\varphi|_{W_0}:\R\rightarrow \scB$
  is a map of $\Cinf$-rings.
  Using the formula \eqref{eq:cinfOpsW} for $f_W$,
  we see that $f_W(r_1, \dots, r_n) = f(r_1, \dots, r_n) \in \R$
  for any real numbers $r_1, \dots, r_n \in \R$, which
  implies that $\R$ is a $\Cinf$-subring of $W$.
  Because $\varphi|_\R:\R\rightarrow\scB$ is a
  unital $\R$-algebra map, we must have $\varphi(r) = r\cdot 1_\scB$,
  hence $\varphi|_\R = u_\scB$.
  So in particular, $\varphi|_\R$ is a $\Cinf$-ring map
  as $u_\scB:\R\rightarrow\scB$ is the unique $\Cinf$-ring
  map out of $\R$. Applying 
  Proposition \ref{Maps out of subring plus a nilpotent ideal upgrade}
  to the $\Cinf$-subring $W_0=\R$ and the ideal $I:=\mf{m}$
  tells us that $\varphi:W\rightarrow\scB$ is a $\Cinf$-ring map.
\end{rem}

\begin{defn}
  \label{Def of m adically separated}
  A local $\Cinf$-ring $F$ with maximal ideal $\mathfrak{m}$ is
  \emph{$\mathfrak{m}$-adically separated} if 
  $\cap_{k\geq 0} \mathfrak{m}^k = 0$.
\end{defn}

Proposition \ref{Maps A to F upgrade}
generalizes \cite{MR}*{Proposition 3.20}. 
We do not need the added generality in this paper.
However, our formulation allows us
to present a proof that avoids using 
the Krull topology or writing $\scA$ as
a colimit of finitely generated $\Cinf$-rings.

\begin{prop} 
  \label{Maps A to F upgrade} 
  Suppose that $F$ is an $\mathfrak{m}$-adically separated 
  local $\Cinf$-ring and that $\scA$ is a $\Cinf$-ring.
  Then, any $\R$-algebra map $\varphi:\scA\rightarrow F$ is 
  automatically a $\Cinf$-ring map.
\end{prop}
\begin{proof}
  Because $u_F:\R\rightarrow F$ is a section of the quotient map
  $F\rightarrow F/\mathfrak{m}=\R$, the exact sequence 
  of $\R$-modules
  $0\rightarrow \mathfrak{m} \hookrightarrow F \rightarrow F/\mathfrak{m} = \R \rightarrow 0$
  splits. We obtain an isomorphism $F=\R\oplus\mathfrak{m}$ of 
  $\R$-vector spaces.

  Fix a smooth function $f\in\Cinf(\Rn)$ and elements $a_1,\dots, a_n\in\scA$.
  It is enough to argue that
  \begin{align*}
    \varphi(f_\scA(a_1,\dots, a_n)) - f_F(\varphi(a_1), \dots, \varphi(a_n)) \in \mathfrak{m}^{k+1}
  \end{align*}
  for every natural number $k\geq 0$, because doing so will imply that
  \begin{align*}
    \varphi(f_\scA(a)) - f_F(\varphi(a))\in \cap_{k\geq 0} \mathfrak{m}^k = 0.
  \end{align*}
  Equivalently, $\varphi(f_\scA(a)) = f_F(\varphi(a))$ from which 
  it follows that $\varphi:\scA\rightarrow F$ is a map of $\Cinf$-rings.
  Throughout the rest of this proof, we will
  fix $k\geq 0$ and use the isomorphism
  $F=\R\oplus\mathfrak{m}$ to uniquely write 
  \begin{align}
    \varphi(a_i) = u_F(r_i) + M_i \label{eq:decompVarphiAi}
  \end{align}
  for $r_i\in\R$ and $M_i\in\mathfrak{m}$.

  Because $\varphi:\scA\rightarrow F$ is assumed to be a map of $\R$-algebras,
  that is, a map in the slice category $\R/\catname{CRing}$, we have
  \begin{align}
    u_F = \varphi \circ u_\scA. \label{eq:varphiRalgMapAF}
  \end{align}
  It follows that
  \begin{align}
    \varphi\bigl( (\partial^\alpha f)_\scA(u_\scA(r)) \bigr) \stackrel{\text{Lemma \ref{Arity zero lemma}}}{=} 
       (\varphi\circ u_\scA)((\partial^\alpha f)(r)) \stackrel{\eqref{eq:varphiRalgMapAF}}{=}
       u_F((\partial^\alpha f)(r)) \label{eq:ufPartial}
  \end{align}
  and 
  \begin{align}
    \varphi(a_i - u_\scA(r_i)) \stackrel{\eqref{eq:varphiRalgMapAF}}{=} \varphi(a_i) - u_F(r_i)
       \stackrel{\eqref{eq:decompVarphiAi}}{=} M_i. \label{eq:Mi}
  \end{align}
  
  Applying Lemma \ref{Hadamard in a Cinf ring} 
  to $a_1, \dots, a_n, u_\scA(r_1), \dots, u_\scA(r_n) \in \scA$,
  applying the map $\varphi$ to the result, and then
  rewriting using \eqref{eq:ufPartial} and \eqref{eq:Mi} yields
  \begin{align}
    \varphi(f_\scA(a_1,\dots, a_n)) = \sum_{|\alpha| \leq k} \frac{1}{\alpha!}
      u_F((\partial^\alpha f)(r)) \cdot M^\alpha + \sum_{|\alpha| = k+1} 
      \varphi\bigl((g_\alpha)_\scA(a, u_\scA(r))\bigr) \cdot M^\alpha \label{eq:quantityOne}. 
  \end{align}
  Another application of Lemma \ref{Arity zero lemma} 
  tells us that $(\partial^\alpha f)_F(u_F(r)) = u_F((\partial^\alpha f)(r))$.
  Using this together with \eqref{eq:decompVarphiAi}, then applying Lemma
  \ref{Hadamard in a Cinf ring} to 
  $\varphi(a_1), \dots, \varphi(a_n), u_F(r_1), \dots, u_F(r_n) \in F$
  yields
  \begin{align}
    f_F(\varphi(a_1), \dots, \varphi(a_n)) = \sum_{|\alpha| \leq k}
       \frac{1}{\alpha!} u_F((\partial^\alpha f)(r)) \cdot M^\alpha + 
       \sum_{|\alpha| = k+1} (g_\alpha)_F(\varphi(a), u_F(r)) \cdot M^\alpha. \label{eq:quantityTwo}
  \end{align}
  Because $|\alpha| = k+1$ implies that $M^\alpha \in \mathfrak{m}^{k+1}$,
  a comparison of \eqref{eq:quantityOne} and \eqref{eq:quantityTwo}
  implies that $\varphi(f_\scA(a)) \equiv f_F(\varphi(a)) \pmod{\mf{m}^{k+1}}$.
  Equivalently, $\varphi(f_\scA(a)) - f_F(\varphi(a)) \in \mathfrak{m}^{k+1}$
  which is what we wanted to show.
\end{proof}
\begin{rem}
  Note that every Weil algebra is local and $\mathfrak{m}$-adically
  separated because $\mathfrak{m}^{k+1} = 0$ where $k$ is the order of $W$.
  As a special case of Proposition \ref{Maps A to F upgrade}, 
  we recover the fact that any $\R$-algebra 
  map $\varphi:\scA\rightarrow W$ is automatically a $\Cinf$-ring map.
\end{rem}

\subsection{Limits and colimits of Weil algebras}
So far, we know that the $\R$-algebra structure on a Weil algebra $W$
uniquely determines a $\Cinf$-ring structure on $W$
by Proposition \ref{C infinity operations in a Weil algebra}. 
Any morphism $\varphi:W_1\rightarrow W_2$ of Weil algebras is
automatically a map of $\Cinf$-rings, which is a consequence of
either Proposition \ref{Maps out of subring plus a nilpotent ideal upgrade}
or Proposition \ref{Maps A to F upgrade}. It follows that the inclusion
\begin{align*}
  \iota:\catname{Weil}_1\rightarrow\Cinfring, \quad \iota(W_1\xrightarrow{\varphi} W_2) := W_1\xrightarrow{\varphi} W_2
\end{align*}
is a functor, and that $\catname{Weil}_1$ is a full subcategory 
of $\Cinfring$.

\begin{prop}
  \label{Limits of Weil alg}
  Suppose $D:J\rightarrow\catname{Weil}_1$ is a diagram in 
  $\catname{Weil}_1$. If the limit cone $(W,\pi_j)$ of $D$
  exists in $\catname{CAlg}_\R$ and the vertex $W$ of the
  limit cone is a Weil algebra, then $(W,\pi_j)$ is also
  a limit cone in $\Cinfring$. It is also a limit cone in 
  $\catname{Weil}$, and in $\catname{Weil}_1$ with the
  added assumption that $W$ is 
  an object of $\catname{Weil}_1$.
\end{prop}
\begin{proof}
  Let $W_j := D(j)$ for $j\in J$.
  We begin by pointing out that each leg $\pi_j:W\rightarrow W_j$ 
  of the cone $(W, \pi_j)$ is a map of $\Cinf$-rings by 
  Proposition \ref{Maps A to F upgrade} because the target
  $W_j$ of each $\pi_j:W\rightarrow W_j$
  is a Weil algebra. Thus, $(W, \pi_j)$ is also a cone
  over the diagram $\iota D: J\rightarrow \Cinfring$.

  Suppose $(\scA, \varphi_j)$ is a cone on $\iota D$.
  Composing with the forgetful functor $U:\Cinfring\rightarrow\catname{CAlg}_\R$,
  $(\scA,\varphi_j)$ is also a cone over $U \iota D = D$. So, there exists
  a unique map $\varphi:\scA\rightarrow W$ of $\R$-algebras such
  that $\varphi_j = \pi_j \circ \varphi$.
  Then $\varphi:\scA\rightarrow W$
  is a $\Cinf$-ring map by Proposition \ref{Maps A to F upgrade}
  because we have assumed that $W$ is a Weil algebra.
  It follows that $(W, \pi_j)$ is a limit cone in $\Cinfring$.

  The assertion about $(W,\pi_j)$ being a limit cone in both
  $\catname{Weil}_1$ and $\catname{Weil}$
  follows from running the above argument
  while letting the test object $\scA$ be an object of
  $\catname{Weil}_1$ and $\catname{Weil}$ respectively.
  This works because the inclusions
  \begin{align*}
    \catname{Weil}_1 \hookrightarrow \catname{Weil} \hookrightarrow \Cinfring
  \end{align*}
  are full.
\end{proof}

\begin{rem}
  We would like to explain why the hypotheses of Proposition
  \ref{Limits of Weil alg} are somewhat fussy.
  Suppose that $J$ is the discrete diagram consisting
  of two objects. Then the limit of $D$ exists in $\catname{CAlg}_\R$. 
  It is the product $W_1 \times W_2$ in $\catname{CAlg}_\R$ where
  both $W_1$ and $W_2$ happen to be Weil algebras. But the $\R$-algebra
  product $W_1\times W_2$ is not local, so it is not a Weil algebra.
  For this reason, Proposition \ref{Limits of Weil alg} does not apply.
\end{rem}

  Foundational pullbacks and equalizers in 
  $\catname{Weil}_1$ satisfy the hypotheses of 
  Proposition \ref{Limits of Weil alg}.
  It follows that the 
  inclusion functor $\catname{Weil}_1\rightarrow\Cinfring$
  preserves Leung limits.
  The following result dualizes Proposition \ref{Limits of
  Weil alg}, which will be useful for arguing that
  the inclusion $\iota:\catname{Weil}_1\rightarrow\Cinfring$
  is strong monoidal.

\begin{prop}
  \label{Colimits of Weil alg}
  Suppose $D:J\rightarrow \catname{Weil}_1$ is a diagram
  in $\catname{Weil}_1$. If the colimit cone $(W, \kappa_j)$
  exists in $\catname{CAlg}_\R$ and the vertex $W$ of the colimit
  cone is a Weil algebra, then $(W,\kappa_j)$ is also a colimit
  cone in $\Cinfring$. It is also a colimit cone in 
  $\catname{Weil}$, and in $\catname{Weil}_1$ with the
  added assumption that $W$ is 
  an object of $\catname{Weil}_1$.
\end{prop}
\begin{proof}
  The claim follows from using 
  Proposition \ref{Maps out of subring plus a nilpotent ideal upgrade}
  to reverse the arrows in the argument we gave to prove 
  Proposition \ref{Limits of Weil alg}.
  We provide the details regardless.

  Let $W_j := D(j)$ for $j \in J$. Because the source $W_j$ of 
  each leg $\kappa_j$ of the cocone is a Weil algebra,
  each $\kappa_j:W_j\rightarrow W$ is a map of $\Cinf$-rings
  by Proposition \ref{Maps out of subring plus a nilpotent ideal upgrade}.
  So, $(W,\kappa_j)$ is a cocone under the diagram $\iota D:J\rightarrow\Cinfring$.

  Suppose $(\scA, \varphi_j)$ is a cocone under $\iota D$.
  Then $(\scA, \varphi_j)$ is a cocone under $U\iota D = D$, so
  there exists a unique map $\varphi:W\rightarrow \scA$ of $\R$-algebras
  such that $\varphi_j = \varphi \circ \kappa_j$. Because the source
  of the map $\varphi$ is a Weil algebra by hypothesis on $W$,
  $\varphi:W\rightarrow\scA$ is a $\Cinf$-ring map by Proposition
  \ref{Maps out of subring plus a nilpotent ideal upgrade}.
  It follows that $(W, \kappa_j)$ is a colimit cocone in $\Cinfring$.
  
  The assertions about $\catname{Weil}$ and $\catname{Weil}_1$ follow 
  from the same argument as the one given in Proposition \ref{Limits of Weil alg}.
\end{proof}

  Special cases of Proposition \ref{Colimits of Weil alg} imply that
  the inclusion $\iota:\catname{Weil}_1 \rightarrow \Cinfring$
  preserves coproducts in $\catname{Weil}_1$ and the initial
  object $\R$. 
  In particular, we have an isomorphism of $\Cinf$-rings 
  $\iota(W_1 \otimes_\R W_2) = \iota(W_1) \otimes_\infty \iota(W_2)$
  and $\iota(\R) = \R$.

\begin{thm}
  \label{T str on Cinfring}
  The inclusion $(\catname{Weil}_1, \otimes_\R) \rightarrow (\Cinfring, \otimes_\infty)$
  is a Leung functor. Thus, $\Cinfring$ is a tangent category with
  tangent bundle functor $-\otimes_\infty \Dual:\Cinfring\rightarrow\Cinfring$.
\end{thm}
\begin{proof}
  Strong monoidality of $\iota$ follows from Proposition
  \ref{Colimits of Weil alg}. Preservation of the Leung limits follows
  from Proposition \ref{Limits of Weil alg}.
\end{proof}

\section{A Tangent Structure on \texorpdfstring{$\Cinfring^\catname{op}$}{C-infinity ring}}

The main goal of this section is to show that the tangent
structure on $\Cinfring$ of Theorem \ref{T str on Cinfring}
is dualizable. To do this, we need to show that
the functor $-\otimes_\infty\Dual:\Cinfring\rightarrow\Cinfring$
admits a left adjoint. For this reason, and others that will
become clear later, we will need to understand 
coproducts of the form $\scA\otimes_\infty W$ where 
$\scA$ is a $\Cinf$-ring and $W$ is a Weil algebra first.
\begin{rem}
  In general, computing the coproduct of two $\Cinf$-rings
  is not straightforward because it usually differs from
  the $\R$-algebra coproduct $\otimes_\R$.
  For instance, if $M$ and $N$ are smooth 
  manifolds, then there is an isomorphism 
  \begin{align*}
    \Cinf(M)\otimes_\infty\Cinf(N) = \Cinf(M\times N)
  \end{align*}
  of $\Cinf$-rings. 
\end{rem}

\subsection{The coproduct $\scA\otimes_\infty W$}

Suppose $W$ is a Weil algebra. 
We'll let $d:=\dim_\R W$ denote the dimension of $W$.
A choice of basis yields a vector space isomorphism
$\phi:W\rightarrow \R^d$, which makes $W$ into
a smooth manifold where $\phi$ is the single
global chart. If we choose a different basis, 
we obtain a different $\R$-vector space isomorphism
$\phi':W\rightarrow \R^d$. Because there is an element
$S\in GL(\R^d)$ such that $\phi = S \circ \phi'$,
the manifold structure on $W$ does not depend 
on $\phi$.

\begin{rem}
  Throughout this paper, we always assume that 
  a basis for any Weil algebra $W$ is compatible 
  with the splitting $W=\R\oplus\mf{m}$, meaning
  that $e_1:=1\in \R$ and $e_2, \dots, e_d\in\mf{m}$.
\end{rem}

\begin{lemma}
  \label{Image of W Hat is actually in Euc}
  Suppose $W$ is a Weil algebra and 
  let $\phi:W\rightarrow\R^d$ be 
  a global chart for $W$, which is equivalent
  to a choice of basis of $W$.
  Then, $W$ may be identified 
  with a functor
  $W_\phi:\catname{Euc}\rightarrow\catname{Euc}$
  that preserves finite products.
\end{lemma}
\begin{proof}
If $f:\R^n\rightarrow\R^p$ is a map in $\catname{Euc}$,
say $f=(f_1, \dots, f_p)$, we define
$W_\phi(f)$ to be the map making the square
\[
\begin{tikzcd}[row sep=large, column sep=large]
  (\R^d)^{\times n} \arrow[r, dashed, "W_{\phi}(f)"] \arrow[d, "(\phi^{-1})^{\times n}"']
    & (\R^d)^{\times p} \\
  W^{\times n} \arrow[r, "W(f)"'] & W^{\times p} \arrow[u, "\phi^{\times p}"']
\end{tikzcd}
\]
commute at the level of sets. Inspection of \eqref{eq:cinfOpsW} implies 
that $W(f)=((f_1)_W, \dots, (f_p)_W)$ is a map in $\catname{Man}$. 
It follows that $W_\phi(f)$ is a map in $\catname{Euc}$. 
Functoriality of $W_\phi$ and the claim about preservation of finite
products follows immediately from the fact that $W$ has
these properties. We omit the details.
\end{proof}
\begin{rem}
  \label{Independence of basis}
  In Lemma \ref{Image of W Hat is actually in Euc}, choosing
  a different chart $\psi:W\rightarrow \R^d$
  for $W$ produces a functor $W_\psi$ naturally
  isomorphic to $W_\phi$.
  Let $S:=\psi\phi^{-1}\in GL(\R^d)$ denote
  the change of basis.
  For any $f:\R^n\rightarrow \R^p$ 
  in $\catname{Euc}$, the upper and lower squares in the diagram
\[
\begin{tikzcd}[row sep=large, column sep=huge]
(\R^d)^{\times n} \arrow[r, "W_\phi(f)"] \arrow[d, "(\phi^{-1})^{\times n}"]
  & (\R^d)^{\times p} \arrow[d, "(\phi^{-1})^{\times p}"'] \\
W^{\times n} \arrow[r, "W(f)"] \arrow[d, "\psi^{\times n}"]
  & W^{\times p} \arrow[d, "\psi^{\times p}"'] \\
(\R^d)^{\times n} \arrow[r, "W_\psi(f)"']
  & (\R^d)^{\times p}
\arrow[from=1-1, to=3-1, bend right=45, "S^{\times n}"']
\arrow[from=1-2, to=3-2, bend left=45, "S^{\times p}"]
\end{tikzcd}
\]
  commute by definition of $W_\phi$ and $W_\psi$ respectively.
  We conclude that
  \begin{align*}
    W_\phi\Rightarrow W_\psi, \quad \{ S^{\times n} \}_{n\geq 0}
  \end{align*}
  is a natural isomorphism of functors $\catname{Euc}\rightarrow\catname{Euc}$,
  which shows that the identification of $W$ with an endofunctor on
  $\catname{Euc}$ does not depend on the choice of basis.
\end{rem}

\begin{prop}
  Suppose $\scA$ is a $\Cinf$-ring and that
  $W$ is a Weil algebra with global chart
  $\phi:W\rightarrow\R^d$.
  Then, 
  \begin{align*}
    \scA\circ W_\phi:\catname{Euc}\rightarrow\catname{Set}
  \end{align*}
  is a $\Cinf$-ring, and its underlying 
  $\R$-algebra is $\scA\otimes_\R W$.
\end{prop}
\begin{proof}
  By Lemma \ref{Image of W Hat is actually in Euc},
  $W_\phi:\catname{Euc}\rightarrow\catname{Euc}$ is a functor
  that preserves finite products. It follows that the composite
  functor
  $\scA\circ W_\phi:\catname{Euc}\rightarrow\catname{Set}$
  also preserves finite products because $\scA$ is a 
  $\Cinf$-ring.
  
  Let $e_1, e_2, \dots, e_d$ denote the basis of $W$
  corresponding to the chart $\phi$. 
  From now on, we freely use the isomorphism $W=\R^d$ determined
  by this choice of basis.
  Let $\lambda_{ij}^l\in\R$ denote the structure constants
  of the $\R$-algebra multiplication in $W$, so
  \begin{align*}
    e_i e_j = \sum_{l=1}^d \lambda_{ij}^l e_l.
  \end{align*}

  The underlying set of $\scA\circ W_\phi$,
  which we get by evaluation at the object $\R$,
  is
  \begin{align*}
    (\scA\circ W_\phi)(\R) = \scA(\R^d) = \scA^{\times d}.
  \end{align*}
  We have used the fact
  that $\phi$ is an isomorphism and that $\scA$ preserves
  finite products here. 

  Now that we know its underlying set,
  we can argue that the underlying $\R$-algebra
  of $\scA\circ W_\phi$ is $\scA\otimes_\R W$.
  Let $m(x,y):=xy\in\Cinf(\R^2)$.
  The $\R$-algebra multiplication in $W$ is
  \begin{align*}
    W_\phi(m) :W\times W\rightarrow W, \quad W_\phi(m) := (m_W^1, \dots, m_W^d),
  \end{align*}
  where the 
  $l$th component of $W_\phi(m)$ is
  \begin{align*}
    m_W^l: \R^d\times \R^d \rightarrow \R, \quad 
       (w_1, \dots, w_d,v_1, \dots v_d) \mapsto \sum_{i,j} \lambda_{ij}^l w_i v_j.
  \end{align*}
  Because $\scA$ is a functor that preserves finite products,
  the $l$th component of $(\scA\circ W_\phi)(m)$ is
  \begin{align*}
    (m_W^l)_\scA:\scA^d\times\scA^d\rightarrow \scA, \quad 
       (a_1, \dots, a_d, b_1, \dots, b_d) \mapsto \sum_{i,j} \lambda_{ij}^l a_i b_j,
  \end{align*}
  which is precisely the $\R$-algebra multiplication in 
  $\scA\otimes_\R W$ expressed in the basis $e_1, \dots, e_d$.
  Performing analogous reasoning, addition and scalar multiplication are seen to be
  componentwise by applying $\scA\circ W_\phi$ to the maps $(x,y)\mapsto x+y$
  and $x\mapsto rx$ respectively.
  Thus,
  \begin{align}
    \scA^{\times d} \rightarrow \scA\otimes_\R W, \quad
      (a_1, \dots, a_d) \mapsto \sum_{l=1}^d a_l\otimes e_l \label{eq:fancyTheta}
  \end{align}
  is the desired isomorphism of $\R$-algebras.
\end{proof}

  Going forward, we suppress the isomorphism \eqref{eq:fancyTheta}
  and just treat the underlying $\R$-algebra of 
  $\scA\circ W_\phi$ as the $\R$-algebra
  tensor product $\scA\otimes_\R W$.
  When we say that $\scA\otimes_\R W$ is a $\Cinf$-ring,
  we are referring to this $\Cinf$-ring structure.
  It does not depend on the choice of basis of $W$ 
  by Remark \ref{Independence of basis}.

  We also note the isomorphisms of $\R$-vector spaces
  \begin{align}
    \scA\otimes_\R W = \scA\otimes_\R (\R\oplus\mathfrak{m})
       = (\scA\otimes_\R \R) \oplus (\scA\otimes_\R \mathfrak{m})
       = \scA \oplus I \label{eq:splittingATensorW}
  \end{align}
where we let $I:=\scA\otimes_\R\mathfrak{m}$.
We really mean $a\otimes 1$ when we consider
$a\in\scA$ as an element of $\scA\otimes_\R W$, but we 
notationally suppress this identification.

\begin{lemma}
  \label{Inclusion of A into A tensor W is a map of Cinf rings}
  If $\scA$ is a $\Cinf$-ring and $W$ is a Weil algebra,
  then both 
  $\iota_W:W\rightarrow \scA\otimes_\R W$, $w\mapsto 1\otimes w$,
  and 
  $\iota_\scA:\scA\rightarrow\scA\otimes_\R W$, $a\mapsto a\otimes 1$
  are maps of $\Cinf$-rings.
\end{lemma}
\begin{proof}
  Because $\iota_W$ is an $\R$-algebra map whose source is a 
  Weil algebra, it is a $\Cinf$-ring map by Proposition
  \ref{Maps out of subring plus a nilpotent ideal upgrade}.

  We now argue that $\iota_\scA$ is a $\Cinf$-ring map.
  Recall that the unit of the $\R$-algebra structure on $W$
  \begin{align*}
    u_W:\R\rightarrow W, \quad r \mapsto r\cdot 1_W
  \end{align*}
  is the unique $\Cinf$-ring map from $\R$ to $W$. 
  In the chart $\phi:W\rightarrow\R^d$, 
  we obtain a coordinate expression
  \begin{align*}
    j:\R\rightarrow\R^d, \quad j(r) := \phi(u_W(r)) = (r, 0, \dots, 0)
  \end{align*}
  for $u_W$.
  Looking at the functors corresponding to these $\Cinf$-rings,
  it follows that the map $j^{\times n}:\Rn\rightarrow (\R^d)^n$
  is the component corresponding to the object $\Rn\in\catname{Euc}$
  of a natural transformation $u:\id_{\catname{Euc}}\Rightarrow W_\phi$. 
  Applying $\scA$, we get a natural transformation 
  $\scA u : \scA\Rightarrow \scA\circ W_\phi$
  whose component at $\R$ is a map of $\Cinf$-rings 
  \begin{align*}
    \scA(j):\scA\rightarrow \scA\otimes_\R W, \quad a \mapsto (a, 0, \dots, 0).
  \end{align*}
  Writing $\scA(j)$ in a coordinate-free manner, we see that
  $\scA(j) = \iota_\scA$, so the claim follows.

\end{proof}
\begin{rem}
  In the preceding proof, we have used the fact that 
  the identity functor $\id_{\catname{Euc}}$ corresponds
  to the $\Cinf$-ring $\R$.
\end{rem}

\begin{prop}
  \label{Operations on A tensor W}
  Suppose $\scA$ is a $\Cinf$-ring and $W$ is a Weil algebra
  of order $k$. The operation in the $\Cinf$-ring
  $\scA\otimes_\R W$ corresponding to $f\in\Cinf(\Rn)$
  is given by
  \begin{align}
    f_{\scA\otimes_\R W} (a_1 + M_1, \dots, a_n + M_n) =
       \sum_{|\alpha|\leq k} \frac{1}{\alpha !} 
       (\partial^\alpha f)_\scA(a_1, \dots, a_n) \cdot M^\alpha \label{eq:operationsOnATensorW}
  \end{align}
  where $a_i\in\scA$, $M_i\in I:=\scA\otimes_\R \mathfrak{m}$,
  and we are using the splitting \eqref{eq:splittingATensorW}.
\end{prop}
\begin{proof}
  Because $\mathfrak{m}^{k+1}=0$, 
  $I$ is an ideal in $\scA\otimes_\R W$
  such that $I^{k+1} = 0$.
  Thus, the operation corresponding to $f\in\Cinf(\Rn)$
  is
  \begin{align*}
    f_{\scA\otimes_\R W}(a_1+M_1, \dots, a_n+M_n) =
      \sum_{|\alpha|\leq k} \frac{1}{\alpha!} 
      (\partial^\alpha f)_{\scA\otimes_\R W}(a_1,\dots, a_n) \cdot M^\alpha
  \end{align*}
  by Lemma \ref{Hadamard in a Cinf ring nilpotent}.  
  Lemma \ref{Inclusion of A into A tensor W is a map of Cinf rings}
  implies that $\iota_\scA:\scA\rightarrow\scA\otimes_\R W$ is a 
  map of $\Cinf$-rings. It follows that
  \begin{align*}
    (\partial^\alpha f)_\scA(a_1,\dots, a_n) = 
       (\partial^\alpha f)_{\scA\otimes_\R W}(a_1,\dots, a_n), 
  \end{align*}
  which establishes \eqref{eq:operationsOnATensorW}.
\end{proof}

\begin{thm}
  \label{Coproduct of A and W in Cinfring}
  If $\scA$ is a $\Cinf$-ring and $W$ is a Weil algebra
  of order $k$,
  then $(\scA\otimes_\R W, \iota_\scA, \iota_W)$ is the 
  coproduct of $\scA$ and $W$ in the category of $\Cinf$-rings,
  where the $\Cinf$-ring structure on $\scA\otimes_\R W$ is
  given by \eqref{eq:operationsOnATensorW}.
\end{thm}
\begin{proof}
  Suppose $\varphi_1:\scA\rightarrow\scB$ and 
  $\varphi_2:W\rightarrow\scB$ are $\Cinf$-ring maps.
  Because $\scA\otimes_\R W$ is a coproduct in 
  the category of $\R$-algebras, there exists
  a unique $\R$-algebra map 
  \begin{align}
    \varphi:\scA\otimes_\R W \rightarrow \scB, \quad \varphi(a\otimes w):=\varphi_1(a)\varphi_2(w)
  \end{align}
  such that $\varphi \iota_\scA = \varphi_1$ and $\varphi \iota_W
  = \varphi_2$.
  
  Observe that we have the $\R$-vector space isomorphism
  $\scA\otimes_\R W = \scA \oplus I$ where 
  $I:=\scA\otimes_\R \mathfrak{m}$
  is an ideal such that $I^{k+1}=0$. 
  Because $\iota_\scA:\scA\rightarrow\scA\otimes_\R W$
  is a $\Cinf$-ring map by Lemma 
  \ref{Inclusion of A into A tensor W is a map of Cinf rings},
  $\scA\subseteq\scA\otimes_\R W$ is a $\Cinf$-subring. 
  The equation
  $\varphi \iota_\scA = \varphi_1$ implies that
  $\varphi_1 = \varphi|_\scA:\scA\rightarrow\scB$ is
  a $\Cinf$-ring map. Thus, we may apply 
  Proposition \ref{Maps out of subring plus a nilpotent ideal upgrade}
  to conclude that $\varphi:\scA\otimes_\R W\rightarrow \scB$
  is a map of $\Cinf$-rings.

  Suppose $\varphi':\scA\otimes_\R W\rightarrow \scB$
  is another $\Cinf$-ring map such that
  $\varphi' \iota_\scA = \varphi_1$ and 
  $\varphi' \iota_W = \varphi_2$. 
  These equations hold in the underlying
  $\R$-algebras, so $\varphi'=\varphi$
  by uniqueness of maps out of the 
  $\R$-algebra coproduct $\scA\otimes_\R W$.
\end{proof}

\begin{cor}
  \label{Maps involving tensoring with a Weil algebra}
  Consider a map $\varphi:\scA\rightarrow \scB$ of
  $\Cinf$-rings and a map $\Phi:W\rightarrow V$ of 
  Weil algebras.
  The map $\varphi\otimes_\infty\Phi:\scA\otimes_\infty W
  \rightarrow \scB\otimes_\infty V$ induced
  by the pair $(\iota_\scB \varphi, \iota_V \Phi)$
  satisfies
  \begin{align*}
    (\varphi \otimes_\infty \Phi)(a\otimes w) = \varphi(a) \otimes \Phi(w).
  \end{align*}
  In other words, $\varphi\otimes_\infty \Phi$ coincides with
  the map $\varphi\otimes_\R \Phi$ on the underlying 
  $\R$-algebras.
\end{cor}
\begin{proof}
  By Theorem \ref{Coproduct of A and W in Cinfring},
  \begin{align*}
    (\varphi\otimes_\infty \Phi)(a \otimes w) = 
    \iota_\scB(\varphi(a)) \cdot \iota_V(\Phi(w)) =
    (\varphi(a) \otimes 1) \cdot (1 \otimes \Phi(w)) =
    \varphi(a) \otimes \Phi(w).
  \end{align*}
\end{proof}

\begin{exam}
  \label{A tensor Dual and t str on Cinfring in detail}
  We can now more concretely describe the tangent bundle
  functor on $\Cinfring$ of Theorem \ref{T str on Cinfring}.
  Consider the Weil algebra $\Dual$ together with the basis
  $1, \epsilon$. For any $\Cinf$-ring $\scA$, the operation 
  in $\scA\otimes_\infty\Dual$ corresponding to the
  smooth function $f\in\Cinf(\Rn)$ is given by
  \begin{align*}
    f_{\scA\otimes_\infty\Dual}(a_1+N_1 \epsilon, \dots, a_n + N_n \epsilon)
    = f_\scA(a_1, \dots, a_n) + \epsilon
       \sum_{i=1}^n (\partial_i f)_\scA(a_1, \dots, a_n) \cdot N_i
  \end{align*}
  by Theorem \ref{Coproduct of A and W in Cinfring}.

  Similarly, one computes $\scA\otimes_\infty\Dual^{\times 2}$
  and $\scA\otimes_\infty\Dual^{\otimes 2}$.
  Together with Corollary \ref{Maps involving tensoring with a Weil algebra},
  this allows us to explicitly write down the maps for the tangent structure on
  $\Cinfring$ of Theorem \ref{T str on Cinfring}.
  \begin{itemize}
    \item The projection is given by 
    $p_\scA:\scA\otimes_\infty \Dual\rightarrow \scA,
    a+b\epsilon \mapsto a$
    \item The zero section is given by
    $z_\scA:\scA\rightarrow \scA\otimes_\infty \Dual,
    a\mapsto a$
    \item The sum is given by
    $s_\scA:\scA\otimes_\infty\Dual^{\times 2}\rightarrow \scA\otimes_\infty\Dual,
    a+b\epsilon_1+c\epsilon_2 \mapsto a + (b+c)\epsilon$
    \item The vertical lift is given by
    $\ell_\scA:\scA\otimes_\infty \Dual \rightarrow \scA\otimes_\infty \Dual^{\otimes 2},
    a+b\epsilon \mapsto a+b\epsilon_1\epsilon_2$
    \item The canonical flip is given by
    $c_\scA:\scA\otimes_\infty \Dual^{\otimes 2}\rightarrow \scA\otimes_\infty\Dual^{\otimes 2},
    a+b\epsilon_1+c\epsilon_2+d\epsilon_1\epsilon_2 \mapsto
    a+c\epsilon_1+b\epsilon_2+d\epsilon_1\epsilon_2$
  \end{itemize}
  We note that applying the forgetful functor
  $U:\Cinfring\rightarrow\catname{CAlg}_\R$
  to the above maps produces the tangent structure
  on $\catname{CAlg}_\R$.
\end{exam}

\begin{lemma}
  \label{Lemma Cinf ring maps into B tensor Dual}
  There is a bijective correspondence between
  $\Cinf$-ring maps $\varphi:\scA\rightarrow\scB\otimes_\infty\Dual$
  and pairs $(\upphi,X)$ where $\upphi:\scA\rightarrow\scB$ is a 
  $\Cinf$-ring map and $X:\scA\rightarrow\scB$ is a $\Cinf$-derivation 
  along $\upphi$.
\end{lemma}
\begin{proof}
  If $\varphi:\scA\rightarrow\scB\otimes_\infty \Dual$ is a map of
  $\Cinf$-rings, 
  then there exist unique $\R$-linear maps
  $\upphi:\scA\rightarrow\scB$ and 
  $X:\scA\rightarrow\scB$ such that
  \begin{align*}
    \varphi(a) = \upphi(a) + \epsilon X(a)
  \end{align*}
  for all $a\in\scA$ because we have an isomorphism
  on the underlying $\R$-vector spaces $\scB\otimes_\infty\Dual
  = \scB\oplus\epsilon\scB$. One can check 
  that $\upphi$ is a $\Cinf$-ring map and that $X$ is
  a $\Cinf$-derivation along $\upphi$ using the 
  operations \eqref{eq:operationsOnATensorW} on 
  $\scB\otimes_\infty\Dual$.

  Given a $\Cinf$-ring map $\upphi:\scA\rightarrow\scB$ and a 
  $\Cinf$-derivation $X:\scA\rightarrow\scB$ along $\upphi$, 
  one can show using \eqref{eq:operationsOnATensorW} that
  \begin{align*}
    \varphi:\scA\rightarrow\scB\otimes_\infty\Dual, \quad \varphi(a):=\upphi(a)+\epsilon X(a)
  \end{align*}
  is a $\Cinf$-ring map.
\end{proof}

\subsection{The tangent structure on $\Cinfringop$}

Lerman and Louis prove that the forgetful functor
$U_\scA:\scA/\Cinfring\rightarrow \catname{Mod}_\scA$ admits
a left adjoint $\cF_\scA:\catname{Mod}_\scA\rightarrow \scA/\Cinfring$
for every $\Cinf$-ring $\scA$ \cite{ELRL}*{Theorem 3.3}. 
If $M$ is an $\scA$-module, one thinks
of $\cF_\scA(M)$ as the $\Cinf$-analogue of the symmetric algebra
construction.  
\begin{prop}
    \label{Lerman Lemma 1 point 2}
Suppose that $\scA$ is a $\Cinf$-ring and that $M$ is an $\scA$-module.
Then, there exists a $\Cinf$-ring $\cF(M)$, an object $\scA\xrightarrow{\varphi_M} \cF(M)
\in\scA/\Cinfring$ and a map
 $M\xrightarrow{\theta_M} \cF(M)$ of $\scA$-modules so that
for any $\scA\xrightarrow{\varphi_\scB} \scB\in \scA/\Cinfring$ and any map
$\psi:M\to U(\scB)$ of $\scA$-modules, there exists a unique map
$\widehat{\psi}:(\scA\xrightarrow{\varphi_M} \cF(M))\to
(\scA\xrightarrow{\varphi_\scB} \scB)$ in $\scA/\Cinfring$ making the diagram
\begin{center}
    \begin{tikzcd}[row sep=large, column sep=large]
        M \arrow[r, "\theta_M"] \arrow[rd, "\psi"'] & U(\mathcal{F}(M)) \arrow[d, dashed, "U(\widehat{\psi})"] \\
        & U(\scB)
    \end{tikzcd}
\end{center}
commute.
\end{prop}
\begin{proof}
    This is a restatement of the adjunction $\cF_\scA \dashv U_\scA$ 
    using the language of universal arrows.
\end{proof}

Let $\mathscr{A}$ be a $\Cinf$-ring, $M:=\Omega^1_\scA$ the $\scA$-module of 
K\"{a}hler differentials, and $d_\scA:\scA\rightarrow \Omega_\scA^1$ the universal $\Cinf$-derivation. 
By applying Proposition \ref{Lerman Lemma 1 point 2} to the $\scA$-module $M$, we obtain a morphism 
$\phiO:\mathscr{A}\rightarrow\FOmega_\scA$ of $\Cinf$-rings and a morphism 
$\thetaO:\Omega^1_\scA\rightarrow\FOmega_\scA$ of $\mathscr{A}$-modules. 

\begin{lemma}    
    \label{Universal arrow for Fomega kahler is a Cinf ring map}
    The map
    \begin{align}
        \eta_\scA:\scA\rightarrow \FOmega_\scA\otimes_\infty\Dual, \quad \eta_\scA(a) := \varphi_M(a)+\epsilon(\theta_M\circ d_\scA)(a). \label{eq:defnEtascA}
    \end{align}
    is a map of $\Cinf$-rings.
\end{lemma}
\begin{proof}
    Because $\phiO:\scA\rightarrow\FOmega_\scA$ is a morphism of $\Cinf$-rings and 
    $\thetaO\circ d_\mathscr{A}:\scA\rightarrow\FOmega_\scA$ is a $\Cinf$-ring 
    derivation along $\phiO$, it follows that
    $\eta_{\mathscr{A}}:\scA\rightarrow \FOmega_\scA\otimes_\infty\Dual$ is a morphism of 
    $\Cinf$-rings by Lemma \ref{Lemma Cinf ring maps into B tensor Dual}.
\end{proof}

\begin{prop}
    \label{Left adjoint of tensor with dual numbers}
    Let $\mathscr{A}$ be a $\Cinf$-ring and $\eta_\scA:\scA\rightarrow\FOmega_\scA\otimes_\infty\Dual$
    the $\Cinf$-ring morphism of Lemma \ref{Universal arrow for Fomega kahler is a Cinf ring map}. 
    Then for any $\Cinf$-ring $\mathscr{B}$ and any morphism 
    $\psi:\mathscr{A}\rightarrow\mathscr{B}\otimes_\infty\Dual$ of $\Cinf$-rings, 
    there exists a unique morphism $\widetilde{\psi}:\FOmega_{\mathscr{A}}\rightarrow\mathscr{B}$ of 
    $\Cinf$-rings such that the diagram
\begin{equation}\label{diag:EtaUnivArrowForTensorDual}
\begin{tikzcd}
	{\mathscr{A}} & {\FOmega_{\mathscr{A}}\otimes_\infty\Dual} \\
	& {\mathscr{B}\otimes_\infty\Dual}
	\arrow["{\eta_\mathscr{A}}", from=1-1, to=1-2]
	\arrow["\psi"', from=1-1, to=2-2]
	\arrow["{(-\otimes_\infty\Dual)\widetilde{\psi}}", dashed, from=1-2, to=2-2]
\end{tikzcd}
\end{equation}
    commutes in the category of $\Cinf$-rings.
\end{prop}
\begin{proof}
    By Lemma \ref{Lemma Cinf ring maps into B tensor Dual}, there exists a unique $\Cinf$-ring map 
    $\upphi:\scA\rightarrow\scB$ and a unique $\Cinf$-derivation $X:\scA\rightarrow\scB$ 
    along $\upphi$ such that 
    \begin{align}
        \psi(a)=\upphi(a)+\epsilon X(a) \label{eq:SplitPsi0}
    \end{align}
    for all $a\in\scA$. By the 
    universal property of K\"{a}hler differentials, there exists a unique morphism 
    $\widetilde{X}:\Omega^1_\scA\rightarrow\scB$ of $\scA$-modules such that 
    \begin{align}
        X = \widetilde{X}\circ d_\scA. \label{eq:KahlerDiffEq1}
    \end{align}
    Applying Proposition \ref{Lerman Lemma 1 point 2} to the object $\upphi\in\scA/\Cinfring$
    and the $\scA$-module map $\widetilde{X}:\Omega^1_\scA\rightarrow\scB$, 
    there exists a unique morphism 
    $\widetilde{\psi}:(\scA\xrightarrow{\varphi_M}\FOmega_\scA)\rightarrow(\scA\xrightarrow{\upphi}\scB)$ 
    in $\scA/\Cinfring$ making the diagram of $\scA$-modules
\begin{equation}\label{diag:RelatePsiAndDelta2}
\begin{tikzcd}
    {\Omega^1_{\mathscr{A}}} & {U(\FOmega_{\mathscr{A}})} \\
    & {U(\mathscr{B})}
    \arrow["\thetaO", from=1-1, to=1-2]
    \arrow["{\widetilde{X}}"', from=1-1, to=2-2]
    \arrow["{U(\widetilde{\psi})}", dashed, from=1-2, to=2-2]
\end{tikzcd}
\end{equation}
    commute. Unwinding the definition of morphisms in $\scA/\Cinfring$ tells us that
    $\widetilde{\psi}:\FOmega_\scA\rightarrow\scB$ is a map of $\Cinf$-rings such that
    $\widetilde{\psi}\circ\varphi_M = \upphi$.
    
    We claim that $\psi=(\widetilde{\psi}\otimes_\infty \id_{\Dual})\circ\eta_\scA$, meaning
    that diagram \eqref{diag:EtaUnivArrowForTensorDual} commutes. 
    Let $a\in\scA$ be arbitrary.
\begin{align*}
    ((\widetilde{\psi}\otimes_\infty \id_{\Dual})\circ\eta_{\mathscr{A}})(a) &= (\widetilde{\psi}\otimes_\infty \id_{\Dual})(\phiO(a)+\epsilon(\thetaO\circ d_{\mathscr{A}})(a)) \\ %
    &\stackrel{\ref{Maps involving tensoring with a Weil algebra}}{=} (\widetilde{\psi}\circ\phiO)(a)+ \epsilon(\widetilde{\psi}\circ\thetaO\circ d_{\mathscr{A}})(a) \\   %
    &\stackrel{\eqref{diag:RelatePsiAndDelta2}}{=} \upphi(a)+\epsilon(\widetilde{X}\circ d_{\mathscr{A}})(a) \\
    &\stackrel{\eqref{eq:KahlerDiffEq1}}{=} \upphi(a)+\epsilon X(a) \\
    &\stackrel{\eqref{eq:SplitPsi0}}{=} \psi(a).
\end{align*}

  To show uniqueness, consider some other $\Cinf$-ring map
  $\widetilde{\psi}':\FOmega_\scA\rightarrow\scB$ such that
  $(\widetilde{\psi}' \otimes_\infty \id_{\Dual})\circ \eta_\scA
  = \psi$. Observe that
  \begin{align*}
    ((\widetilde{\psi}'\otimes_\infty \id_{\Dual}) \circ \eta_\scA)(a) 
    &\stackrel{\eqref{eq:defnEtascA}}{=} (\widetilde{\psi}'\otimes_\infty \id_{\Dual}) 
       (\varphi_M(a)+\epsilon (\theta_M d_\scA)(a)) \\
    &\stackrel{\ref{Maps involving tensoring with a Weil algebra}}{=} (\widetilde{\psi}' \varphi_M)(a) + \epsilon 
       (\widetilde{\psi}' \theta_M d_\scA)(a).
  \end{align*}
  Looking at the first component under the direct sum
  decomposition $\scB\otimes_\infty \Dual = \scB\oplus \epsilon\scB$,
  it follows that $\upphi = \widetilde{\psi}'\varphi_M$, 
  meaning that $\widetilde{\psi}'$ is a morphism in 
  the slice category $\scA/\Cinfring$.
  Functoriality of $U$ tells us that $U(\widetilde{\psi}')$
  is $\scA$-linear, hence $U(\widetilde{\psi}')\theta_M$ is 
  also $\scA$-linear. Looking at the second component
  together with the factorization of $X$ gets us
  \begin{align*}
    \widetilde{\psi}' \theta_M d_\scA = X = \widetilde{X} d_\scA.
  \end{align*}
  The uniqueness part of the universal property of $d_\scA$ implies that  
  $\widetilde{\psi}' \theta_M = \widetilde{X} = \widetilde{\psi} \theta_M$. 
  Since $\widetilde{\psi}'$ is a map in the slice category,
  the uniqueness part of the universal property of $\theta_M$ 
  stated in Proposition \ref{Lerman Lemma 1 point 2} then implies that
  $\widetilde{\psi}' = \widetilde{\psi}$.
\end{proof}

It follows from Proposition \ref{Left adjoint of tensor with dual numbers} that the 
assignment on objects $\scA\mapsto\FOmega_\scA$ extends to a functor $\FOmega_{-}:\Cinfring\rightarrow
\Cinfring$ left adjoint to the functor $-\otimes_\infty\Dual:\Cinfring\rightarrow\Cinfring$.
The universal arrows assemble into a natural transformation
\begin{align*}
    \eta:\id_{\Cinfring}\rightarrow (-\otimes_\infty\Dual)\circ\FOmega_{-}, \quad \eta:=\{\eta_\scA\}_{\scA\in\Cinfring}
\end{align*}
which is the unit of the adjunction $\FOmega_{-}\dashv -\otimes_\infty\Dual$.

Given a tangent category $(\cM, \T)$, 
we provide conditions that allow us to construct
tangent structures on $\cM^{\catname{op}}$.
\begin{prop}{\cite{CC}*{pp.396-397}}
    \label{Cockett and Cruttwell dual tangent structure theorem}
    Suppose $\cM$ is a category with a tangent structure such that the tangent functor 
    $T$ has a left adjoint $T^\circ$, and each $T^{(n)}$ has a left adjoint $(T^{(n)})^\circ$. 
    The category $\cM^{\catname{op}}$ admits a tangent structure where the tangent 
    bundle functor is $T^\circ$. 
\end{prop}
\begin{defn}
    \label{Defn of dual tangent structure}
    If $(\cM, \T)$ is a tangent category satisfying the hypotheses of Proposition
    \ref{Cockett and Cruttwell dual tangent structure theorem}, we call the resulting 
    tangent structure on $\cM^{\catname{op}}$ the \emph{dual tangent structure} and denote it
    by $\T^\circ$.
\end{defn}

\begin{thm}
    \label{Tangent structure on Cinfring op}
    The tangent structure $\T$ on $\Cinfring$ with tangent functor 
    $-\otimes_\infty \Dual:\Cinfring\rightarrow \Cinfring$ induces 
    a dual tangent structure $\T^\circ$ on $\Cinfringop$ with 
    tangent functor 
    \begin{align*}
        \FOmega_{-}:\Cinfringop\rightarrow\Cinfringop.
    \end{align*}
    Furthermore, the dual tangent structure is representable
    with infinitesimal object $\Dual$.
\end{thm}
\begin{proof}
  By Proposition \ref{Left adjoint of tensor with dual numbers},
  the tangent functor $-\otimes_\infty\Dual:\Cinfring
  \rightarrow \Cinfring$ admits a left adjoint
  $\FOmega_{-}:\Cinfring\rightarrow\Cinfring$.
  
  Because both $\Cinfring$ and $\Cinfringop$ are complete and cocomplete,
  \cite{ILL}*{Lemma 2.2.3} implies that the functor
  $-\otimes_\infty \Dual^{\times n}:\Cinfring\rightarrow\Cinfring$
  admits a left adjoint 
  \begin{align*}
    \cF \Omega^{(n)}_{-}:\Cinfring\rightarrow\Cinfring,
    \quad (\cF \Omega^{(n)}_{-})(\scA) := \FOmega_\scA
  \sqcup_\scA \dots \sqcup_\scA \FOmega_\scA
  \end{align*}
  for each natural number $n$.
  Thus, the claim about the dual tangent structure on $\Cinfringop$
  follows from Proposition \ref{Cockett and Cruttwell dual tangent structure theorem}.

  To obtain the claim about the dual tangent structure on $\Cinfringop$ 
  being representable, observe that we have natural isomorphisms
  \begin{align*}
    \FOmega_{-} = (-)^{\Dual}, \quad \cF\Omega_{-}^{(n)} = (-)^{\Dual^{\times n}}
  \end{align*}
  of functors on $\Cinfringop$ because the adjunctions flip
  when considered as functors on the opposite category.
\end{proof}

\subsection{The functor \texorpdfstring{$\FOmega_{-}$}{F Omega} for finitely generated \texorpdfstring{$\Cinf$}{C-infinity}-rings and smooth manifolds}
In this subsection, we explain how to compute the tangent functor
$\FOmega_{-}:\Cinfringop\rightarrow\Cinfringop$ in the special 
cases when the $\Cinf$-ring is finitely generated and when the 
$\Cinf$-ring is smooth functions on a manifold $M$.

\begin{notation}
    We briefly set up the notation used in 
    Proposition \ref{Computing tangent locus with Lerman Louis method}.
    \begin{itemize}
        \item We use angle brackets $\langle \cdot \rangle$ to denote 
        the submodule generated by a set, and parentheses to denote the
        ideal generated by a set.
        \item We will use the letter $\scM$ to denote a module over a
        $\Cinf$-ring because we will need the letter $M$ to denote a smooth manifold.
        \item We will write $\mathbb{F}:\catname{Set} \rightarrow \Cinfring$ to denote
        the free functor that sends a set $S$ to the free $\Cinf$-ring 
        $\mathbb{F}(S)$ on the set $S$.
        \item Lastly, $\theta_\scM: \scM \rightarrow U(\cF(\scM))$ will denote
        the universal arrow of Proposition \ref{Lerman Lemma 1 point 2}.
    \end{itemize}
\end{notation}

Given a presentation of a finitely generated $\Cinf$-ring 
$\scA= \Cinf(\Rn)/I$, Moerdijk and Reyes
define the \emph{tangent locus} of $\scA$ as
the $\Cinf$-ring $\Cinf(\R^{2n})/(I, dI)$ \cite{MR}*{p.66}.
Proposition \ref{Computing tangent locus with Lerman Louis method}
shows that the functor $\FOmega_{-}:\Cinfringop\rightarrow\Cinfringop$
agrees with the tangent locus construction
for finitely generated $\Cinf$-rings.
\begin{prop}
    \label{Computing tangent locus with Lerman Louis method}
    If $\scA$ is a finitely generated $\Cinf$-ring and $\scA= \Cinf(\Rn)/I$ is a
    presentation of $\scA$, then there is an isomorphism of $\Cinf$-rings
    \begin{align*}
        \FOmega_\scA= \Cinf(\R^{2n})/ (I, dI).
    \end{align*}
\end{prop}
\begin{proof}
    Choose a presentation $\scA= \Cinf(\Rn)/I$ of the $\Cinf$-ring $\scA$.
    Define the set 
    \begin{align*}
    dI:=\{ df = \sum_{i=1}^n \partial_i f \cdot dx_i \ssep f\in I\}.
    \end{align*}
    Recall that $\Omega_{\Cinf(\Rn)}^1$ is a free $\Cinf(\Rn)$-module
    generated by the set $S:=\{dx_1,\dots,dx_n\}$. By \cite{LD}*{Corollary 6.21}, 
    we obtain an isomorphism 
\begin{align*}
    \Omega_\scA^1 = \Omega_{\Cinf(\Rn)}^1 / \langle dI \rangle
\end{align*}
    of $\scA$-modules.
    
    Let $\scM := \oplus_{i=1}^n \scA \cdot dx_i$
    denote the free $\scA$-module generated by the set $S$.
    Then, we have isomorphisms 
    \begin{align*}
      \cF(\scM) = \scA \otimes_\infty \mathbb{F}(S) = \Cinf(\R^{2n})/I
    \end{align*} 
    of $\Cinf$-rings, and
    the quotient map $\tau:\scM \rightarrow \Omega_\scA^1$ is a surjective
    map of $\scA$-modules such that $\ker \tau =  \langle dI \rangle$.
    The universal arrow $\theta_\scM:\scM\rightarrow U(\cF(\scM))$ sends
    each generator $dx_i$ of $\scM$ to 
    the equivalence class of the smooth function
    \begin{align*}
        \R^{2n}\rightarrow \R, \quad (x_1,\dots,x_n, v_1,\dots,v_n) \mapsto v_i 
    \end{align*}
    in $\Cinf(\R^{2n})/I$.
    It follows that 
    $\theta_\scM$ sends $df$ to the equivalence class of the smooth
    function
    \begin{align*}
        \R^{2n}\rightarrow \R, \quad (x_1,\dots,x_n, v_1,\dots,v_n) \mapsto \sum_{i=1}^n (\partial_i f)(x_1,\dots,x_n) \cdot v_i
    \end{align*}
    for any $f\in\Cinf(\Rn)$. So, $\theta_\scM(\ker \tau) = dI$.
    We obtain isomorphisms of $\Cinf$-rings
    \begin{align*}
      \FOmega_\scA \stackrel{\text{\cite{ELRL}*{Lemma 3.15}}}{=} (\scA \otimes_\infty \mathbb{F}(S)) / (\theta_\scM(\ker\tau))
         \stackrel{\text{\cite{J}*{Example 2.23}}}{=} \Cinf(\R^{2n})/(I,dI).
    \end{align*}

\end{proof}
\begin{rem}
  One consequence of
  Proposition \ref{Computing tangent locus with Lerman Louis method} is
  that the tangent locus does not depend on the presentation of 
  $\scA$ because $\FOmega_\scA$ does not depend on the presentation
  of $\scA$.
\end{rem}

\begin{cor}
  \label{Tangent locus for ideals closed under differentiation}
  If $\scA$ is a finitely generated $\Cinf$-ring and 
  $\scA = \Cinf(\Rn)/I$ is a presentation of $\scA$ where
  $I$ is an ideal that is closed under differentiation, then
  \begin{align*}
    \FOmega_\scA = \scA \otimes_\infty \Cinf(\Rn).
  \end{align*}
\end{cor} %
\begin{proof}
  If $I$ is closed under differentiation, then $(I, dI) = (I)$
  as ideals in $\Cinf(\R^{2n})$.
  The claim then follows immediately from 
  Proposition \ref{Computing tangent locus with Lerman Louis method}.
\end{proof}
\begin{exam}
  \label{Rewritten flat functions example}
  Let $\mf{m}_X^{\infty}\subseteq\Cinf(\Rn)$ denote the ideal of 
  functions that are flat on a closed subset $X\subseteq\Rn$.
  Let $\scA := \Cinf(\Rn)/\mf{m}_X^{\infty}$.
  Because the ideal $\mf{m}_X^{\infty}$ is closed under
  differentiation, Corollary
  \ref{Tangent locus for ideals closed under differentiation}
  implies that $\FOmega_\scA = \scA\otimes_\infty \Cinf(\Rn)$.
  Any function that is flat on all of $\Rn$ must be 
  zero. Thus, $\mf{m}_{\Rn}^\infty$ must be the zero ideal which means 
  that $\Cinf(\Rn)/\mf{m}_{\Rn}^\infty = \Cinf(\Rn)$.
  It follows that
  \begin{align*}
    \FOmega_\scA \stackrel{\text{\cite{J}*{Example 2.23}}}{=} \Cinf(\R^{2n})/(\mf{m}_{X}^\infty, \mf{m}_{\Rn}^\infty)
    \stackrel{\text{\cite{MR}*{Corollary 4.12}}}{=} \Cinf(\R^{2n}) / \mf{m}_{X\times\Rn}^\infty.
  \end{align*}
  We remark that \cite{MR}*{Corollary 4.12} was
  originally proved by Reyes and van Qu\^{e}, and is stated
  in Joyce as \cite{J}*{Proposition 2.29}.
\end{exam}

\begin{prop}
    \label{FOmega gives Cinf TM for a manifold}
    If $M$ is a smooth manifold and $TM$ is the total space of its manifold tangent bundle, 
    then there is an isomorphism of $\Cinf$-rings
    \begin{align*}
        \FOmega_{\Cinf(M)} = \Cinf(TM).
    \end{align*}
\end{prop}
\begin{proof}
    If $E\xrightarrow{p} M$ is a vector bundle and $\scM:= \Gamma_{vb}(E)$ 
    the module of smooth sections,
    it follows by \cite{ELRL}*{Theorem 4.1} that $\cF(\scM)$ is isomorphic to the 
    $\Cinf$-ring $\Cinf(E^\vee)$ of smooth functions on the 
    total space $E^\vee$ of the dual vector bundle
    $E^\vee \rightarrow M$. Because $M$ is a manifold, the module of K\"{a}hler
    differentials $\Omega_{\Cinf(M)}^1$ is isomorphic to the module 
    $\Omega_{\text{dR}}^1(M)$ of de Rham $1$-forms (see Remark
    \ref{Citation for Kdiff one form statement}). 
    Since de Rham one-forms are
    sections of the cotangent bundle $T^*M\rightarrow M$, we 
    obtain isomorphisms
    \begin{align}
        \Omega_{\Cinf(M)}^1 = \Omega_{\text{dR}}^1(M) = \Gamma_{vb}(T^*M) \label{eq:KahlerVb}
    \end{align}
    of $\Cinf(M)$-modules. Applying \cite{ELRL}*{Theorem 4.1} to the cotangent
    bundle of $M$, we obtain isomorphisms of $\Cinf$-rings
    \begin{align*}
        \cF(\Omega_{\Cinf(M)}^1) \stackrel{\eqref{eq:KahlerVb}}{=}
        \cF(\Gamma_{vb}(T^*M)) \stackrel{\text{\cite{ELRL}*{Theorem 4.1}}}{=} 
        \Cinf((T^*M)^\vee) = \Cinf(TM),
    \end{align*}
    so the claim follows.
\end{proof}
\begin{rem}
    \label{Citation for Kdiff one form statement}
    It is stated without proof in \cite{J}*{Example 5.4}
    that the module of K\"{a}hler differentials $\Omega_{\Cinf(M)}^1$ is
    isomorphic to the module of de Rham one-forms $\Omega_{\text{dR}}^1(M)$
    as a $\Cinf(M)$-module. A generalization of this result is stated and proved
    in \cite{FS}*{Proposition 4.7.5}.
\end{rem}
\begin{rem}
    Moerdijk and Reyes prove that if $M$ is a smooth manifold, then
    the tangent locus of $\Cinf(M)$ is isomorphic as a $\Cinf$-ring 
    to smooth functions $\Cinf(TM)$ on the total 
    space of the manifold tangent bundle of $M$
    \cite{MR}*{Proposition 1.12}. Their strategy 
    is to choose an embedding of $M$ in Euclidean space, 
    choose a presentation of the $\Cinf$-ring 
    $\Cinf(M) = \Cinf(\Rn)/(f_1,...,f_m)$, compute
    the tangent locus of $\Cinf(M)$ using this presentation, and then
    compare the result to $\Cinf(TM)$.

    We can use this result to provide the following alternative proof of 
    Proposition \ref{FOmega gives Cinf TM for a manifold}.
    Recall that $\Cinf(M)$ is a finitely presented 
    $\Cinf$-ring whenever $M$ is a smooth manifold. 
    Proposition \ref{Computing tangent locus with Lerman
    Louis method} then implies that $\FOmega_{\Cinf(M)}$
    is isomorphic to
    the tangent locus of $\Cinf(M)$, which is isomorphic to $\Cinf(TM)$ by
    \cite{MR}*{Proposition 1.12}.
\end{rem}

\begin{rem}
    Proposition \ref{FOmega gives Cinf TM for a manifold} implies that 
    $\FOmega_{-}:\Cinfring\rightarrow\Cinfring$ agrees with the manifold tangent
    bundle functor $T:\catname{Man}\rightarrow\catname{Man}$ on objects. 
    More precisely, we have isomorphisms
    \begin{align*}
        \Spec (\FOmega_{\Cinf(M)}) \stackrel{\text{Proposition }\ref{FOmega gives Cinf TM for a manifold}}{=} 
        \Spec (\Cinf(TM)) \stackrel{\text{\cite{J}*{Example 4.17}}}{=} \underline{TM}
    \end{align*}
    of locally $\Cinf$-ringed spaces.
    
\end{rem}

\section{A Tangent Structure on \texorpdfstring{$\Cinf$}{C-infinity}-Schemes}

The first goal of this section is to prove 
Proposition \ref{Proposition AW is complete}. Namely, that if
$\scA$ is a complete $\Cinf$-ring and $W$ is a Weil
algebra, then $\scA\otimes_\infty W$ is also complete.
Once we do this, we will be able to argue that the 
tangent structure on $\Cinfring$ restricts
to a tangent structure on $\Cinfring_{\catname{co}}$.
After this, it will follow from a touch of tangent 
category theory that the tangent structure on 
$\Cinfring_{\catname{co}}$ induces a dual tangent structure 
on $\Cinfring_{\catname{co}}^{\catname{op}}$. As this category
is equivalent to the category $\Caff$ of affine $\Cinf$-schemes,
we obtain the advertised tangent structure in 
Theorem \ref{Caff fg admits a tangent structure}.

\begin{lemma}
  \label{Homeomorphism of R points of A and W}
  If $\scA$ is a $\Cinf$-ring and $W$ 
  is a Weil algebra with unique 
  $\R$-point $p\in\cX_W$, then 
  \begin{align}
    \rho:\cX_\scA \rightarrow \cX_{\scA\otimes_\infty W}, 
    \quad \rho(x) := x\otimes_\infty p \label{eq:defnOfRho}
  \end{align}
  is a homeomorphism.
\end{lemma}
\begin{proof}
  By the universal property of the coproduct, we have
  \begin{align*}
    \cX_{\scA\otimes_\infty W} = \Hom_{\Cinfring}(\scA\otimes_\infty W, \R)
      = \Hom_{\Cinfring}(\scA,\R) \times \Hom_{\Cinfring}(W, \R)
      = \cX_\scA \times \{ p \},
  \end{align*}
  which shows that $\rho$ is a bijection.

  Suppose $z = \sum_{i} a_i e_i \in \scA\otimes_\infty W$.
  Because $p(e_1) = 1$ and $p(e_i) = 0$ for $i\neq 1$,
  we have
  \begin{align}
    (x\otimes_\infty p)(z) \stackrel{\text{Corollary }\ref{Maps involving tensoring with a Weil algebra}}{=} \sum_{i=1}^d x(a_i) p (e_i) \label{eq:homeomorphismEquation}
     = x(a_1).
  \end{align}
  It follows directly from \eqref{eq:homeomorphismEquation} together
  with the definition of the basic opens that 
  $\rho^{-1}(U_z) = U_{a_1}$ 
  and $\rho(U_a) = U_{ae_1}$ for any $a\in\scA$.
  That is, $\rho$ is both continuous and an open map.
\end{proof}

\begin{lemma}
  \label{New localization lemma}
  Suppose $\scA$ is a $\Cinf$-ring, $W$ is a Weil algebra,
  and $x\in\cX_\scA$ is an $\R$-point. Then, we have isomorphisms
  of $\Cinf$-rings
  \begin{align*}
    (\scA\otimes_\infty W)_{x\otimes_\infty p} = \scA_x \otimes_\infty W
      = \scA_x \otimes_\R W,
  \end{align*}
  and the localization map is given by 
  $\pi_{x\otimes_\infty p} = \pi_x \otimes \id_W$.
  In particular,
  \begin{align}
    \pi_{x\otimes_\infty p}(z) = \sum_{i=1}^d \pi_x(a_i) e_i \label{eq:formula}
  \end{align}
  for $z=\sum_i a_i e_i$.
\end{lemma}
\begin{proof}
  Consider a $\Cinf$-ring map $\varphi:\scA\otimes_\infty W
  \rightarrow \scB$, and let $z= \sum_i a_i e_i$. So,
  $z-a_1$ is nilpotent because it is an element of the 
  nilpotent ideal $\scA\otimes_\R \mf{m}$. Since $\varphi$
  is a $\Cinf$-ring map,
  $\varphi(z-a_1) = \varphi(z)-\varphi(a_1)$ is nilpotent in 
  $\scB$.
  Because a nilpotent plus a unit is a unit,
  $\varphi$ inverts $z$ if and only if $\varphi \iota_\scA$
  inverts $a_1$. Recalling that $(x\otimes_\infty p)(z) = x(a_1)$, 
  it follows that $\varphi$ inverts the set 
  $\{ z\in\scA\otimes_\infty W \ssep (x\otimes_\infty p)(z) \neq 0 \}$
  if and only if $\varphi \iota_\scA$ inverts the set
  $\{ a\in \scA \ssep x(a) \neq 0 \}$.

  Now observe that a $\Cinf$-ring map 
  $\scA_x \otimes_\infty W\rightarrow \scB$ corresponds
  to a pair consisting of a $\Cinf$-ring map
  $\scA\rightarrow\scB$ inverting $\{ a\in \scA \ssep x(a) \neq 0 \}$
  and a $\Cinf$-ring map $W\rightarrow\scB$.
  But such a pair corresponds to a $\Cinf$-ring map
  $\scA\otimes_\infty W\rightarrow \scB$ inverting 
  $\{ z \in \scA\otimes_\infty W \ssep (x\otimes_\infty p)(z) \neq 0 \}$
  by the previous paragraph.
  We conclude that
  \begin{align*}
    (\scA\otimes_\infty W)_{x\otimes_\infty p} = \scA_x \otimes_\infty W,
    \quad \pi_{x\otimes_\infty p} = \pi_x \otimes \id,
  \end{align*}
  as we have shown that $\scA_x\otimes_\infty W$ has the
  appropriate universal property. 

  The isomorphism $\scA_x \otimes_\infty W = \scA_x \otimes_\R W$
  and the formula \eqref{eq:formula} follow from 
  Theorem \ref{Coproduct of A and W in Cinfring} and
  Corollary \ref{Maps involving tensoring with a Weil algebra}
  respectively.
\end{proof}
\begin{rem}
  Essentially the same reasoning can be used to show that
  \begin{align*}
    (\scA\otimes_\infty W)\{(\iota_\scA T)^{-1}\} = \scA\{T^{-1}\} \otimes_\infty W,
    \quad \pi_{\iota_\scA T} = \pi_T \otimes \id_W
  \end{align*}
  for any subset $T\subseteq \scA$.
\end{rem}

\begin{prop}
  \label{Proposition AW is complete}
  If $\scA$ is a complete $\Cinf$-ring and
  $W$ is a Weil algebra, then $\scA\otimes_\infty W$
  is a complete $\Cinf$-ring.
\end{prop}
\begin{proof}
  It suffices to show that
  $\varepsilon_{\scA\otimes_\infty W}:
  \scA\otimes_\infty W\rightarrow \Gamma(\Spec(\scA\otimes_\infty W))$
  is bijective, because any bijective map of $\Cinf$-rings is an 
  isomorphism of $\Cinf$-rings. 
     We begin by showing that $\varepsilon_{\scA\otimes_\infty W}:
  \scA\otimes_\infty W\rightarrow \Gamma(\Spec(\scA\otimes_\infty W))$
  is surjective.

    Consider a global section $s:\cX_\scA\rightarrow S_{\scA\otimes_\infty W}$,
  where we identify $\cX_{\scA\otimes_\infty W}$ with $\cX_\scA$
  using the homeomorphism $\rho$ of Lemma \ref{Homeomorphism of R points of A and W}.
    For any $x\in\cX_\scA$,
  \begin{align*}
    s(x) \in (\scA\otimes_\infty W)_{x\otimes_\infty p} = \scA_x \otimes_\R W
  \end{align*}
  by Lemma \ref{New localization lemma} 
  and Theorem \ref{Coproduct of A and W in Cinfring} respectively.
    We can then write
  \begin{align}
    s(x) = \sum_{i=1}^d s_i(x) e_i \label{eq:decompS}
  \end{align}
  for unique elements $s_i(x)\in\scA_x$. The equation \eqref{eq:decompS}
  defines functions $s_i : \cX_\scA\rightarrow S_\scA$
  that are sections of the projection $S_\scA\rightarrow\cX_\scA$.

  For the rest of this argument, we fix a point $x\in\cX_\scA$.
     By construction of $\Spec$, there exists 
  a neighborhood $V\subseteq\cX_\scA$ of $x$ such that
  $s = \mf{s}_{z'}$ on $V$ for some $z':= \sum_{i} a_i' e_i$.
     Because the localization map at $x\otimes_\infty p$
  is $\pi_x\otimes \id_W$,
  \begin{align*}
    \mf{s}_{z'} = \sum_{i=1}^d \mf{s}_{a_i'} e_i,
  \end{align*}
  which implies that $s_i = \mf{s}_{a_i'}$ in the 
  neighborhood $V$.

  The previous paragraph establishes that each 
  $s_i:\cX_\scA\rightarrow S_\scA$ is continuous, because 
  it agrees locally with the continuous section $\mf{s}_{a_i'}$ 
  in some neighborhood of an arbitrary point $x\in\cX_\scA$.
  Because we assumed that $\scA$ is complete, 
  $\varepsilon_\scA$ is in particular surjective. It 
  follows that $s_i = \mf{s}_{a_i}$ for some $a_i\in\scA$,
  not just on a neighborhood, but globally. We conclude that
  \begin{align*}
    s = \sum_{i=1}^d \mf{s}_{a_i} e_i = \mf{s}_z
  \end{align*}
  where $z:= \sum_i a_i e_i$.

  To see that $\varepsilon_{\scA\otimes_\infty W}$ is injective,
  consider an element $z:= \sum_i a_i e_i$,
  so
  \begin{align*}
    \varepsilon_{\scA\otimes_\infty W}(z) = \mf{s}_z = \sum_{i=1}^d \mf{s}_{a_i} e_i.
  \end{align*}
  It follows that if $\mf{s}_z=0$, then $\mf{s}_{a_i}=0$.
  Since $\scA$ is complete, $\varepsilon_\scA$ is injective,
  so each $a_i = 0$, hence $z=0$.
\end{proof}
\begin{rem}
  \label{Remark about AW fairORgerm determined if A is}
  Notice that the injectivity argument in 
  Proposition \ref{Proposition AW is complete} 
  implies that if $\scA$ is germ determined and $W$ is a Weil algebra,
  then $\scA\otimes_\infty W$ is also germ determined, which
  rederives \cite{MR}*{Lemma 1.15}.
  Thus, if $\scA$ is fair and $W$ is a Weil algebra,
  then $\scA\otimes_\infty W$ is also fair.
  This fact can be plugged into the following arguments
  to prove that
  $\Cinfring_{\catname{fa}}^{\catname{op}}$
  and the category $\Caff_{\catname{fa}}$ of fair affine $\Cinf$-schemes
  are both tangent categories.
  We don't further elaborate because we are aiming for 
  more general results.
\end{rem}

  Before we construct the tangent structure on the category of
  affine $\Cinf$-schemes, we will need two results about
  tangent categories. More specifically, we show 
  that tangent structures can be restricted to full
  subcategories, and that tangent structures move
  across adjoint equivalences.
  Both are likely folklore, but we will write
  out proofs anyway.
\begin{notation}
    If $\cN$ is a subcategory of $\cM$,
    we'll write $\End_\cN(\cM)$ to denote the subcategory of $\End(\cM)$ 
    whose objects are functors preserving the subcategory $\cN$. 
\end{notation}

  Suppose $\cN$ is a full subcategory of $\cM$,
  which implies that $\End_\cN(\cM)$ is a full
  subcategory of $\End(\cM)$.
  Precomposition with the inclusion functor $\iota:\cN\hookrightarrow\cM$
  induces a restriction functor
  \begin{align*}
    \iota^*:\End_\cN(\cM)\rightarrow\End(\cN), \quad F \mapsto F\iota.
  \end{align*}
  If $M\in\ob\cN$ is an object such that the $n$-fold 
  pullback object $T^{(n)} M$ formed in $\cM$ is also an object of $\cN$,
  then the entire pullback diagram corresponding to $T^{(n)} M$ formed in 
  $\cM$ is contained in the subcategory $\cN$. It remains a pullback 
  diagram in $\cN$ by hypothesis $\cN$ is a full subcategory.

\begin{prop}
\label{Restricting tangent category structure to certain full subcategories}
Suppose $(\cM, \T)$ is a tangent category with
tangent bundle functor $T:\cM\rightarrow\cM$. 
Let $\cN$ denote a full subcategory of $\cM$ such that
if $M\in\ob\cN$, then $T^{(n)}M\in\ob\cN$ for all natural numbers $n\geq 1$.
Then $\cN$ admits a tangent structure $\T|_\cN$ with 
tangent functor $\iota^* T$.
\end{prop}
\begin{proof}
  By Theorem \ref{Leungs theorem}, the tangent structure
  $\T$ on $\cM$ corresponds to a Leung functor
  \begin{align*}
    \scL:(\catname{Weil}_1, \otimes_\R)\rightarrow (\End(\cM), \circ)
  \end{align*}
  Under this correspondence, $T=\scL(\Dual)$.
  So, the hypotheses on $\cN$ guarantee that the 
  image of $\scL$ is contained in the subcategory $\End_\cN(\cM)$.
  Consider the composite functor
  \begin{align*}
    (\catname{Weil}_1, \otimes_\R) \xrightarrow{\scL} (\End_\cN(\cM), \circ)
       \xrightarrow{\iota^*} (\End(\cN), \circ).
  \end{align*}
  Because $\iota^*$ is strong monoidal and preserves pointwise limit
  diagrams whose objects are in the subcategory $\cN$, it follows
  that $\iota^* \scL$ is a Leung functor. The tangent bundle
  functor for the corresponding tangent structure $\T|_\cN$ on 
  $\cN$ is given by $\iota^*\scL(\Dual) = \iota^* T$, so we are done.
\end{proof}
\begin{rem}
  When we apply Proposition 
  \ref{Restricting tangent category structure to certain full subcategories},
  we refer to the resulting tangent structure $\T|_\cN$ as the 
  \emph{restricted tangent structure} on $\cN$.
\end{rem}

\begin{lemma}
    \label{R dash L is a strong monoidal functor}
    Suppose $L : \cM \rightleftarrows \cN : R$ is an adjoint equivalence.
    Then,
    \begin{align*}
        \Phi:(\End(\cN), \circ) \rightarrow (\End(\cM), \circ), \quad F \mapsto R F L
    \end{align*}
    is a limit-preserving, strong monoidal functor. 
\end{lemma}
\begin{proof}
  Because the adjoint pair $L\dashv R$ is an equivalence 
  of categories, both $L$ and $R$ preserve limits, and
  both the unit $\eta$ and counit $\varepsilon$ are 
  natural isomorphisms. The claim about $\Phi$ preserving
  limits then follows from the fact that limits are computed
  pointwise in the relevant functor categories, and are
  therefore preserved by both $L$ and $R$.
  Using 
  $\varepsilon^{-1}:\id_\cN\rightarrow LR$, we obtain isomorphisms
  \begin{align*}
    \Phi(GF) = RGFL = RGLRFL = \Phi(G)\Phi(F).
  \end{align*}
  Using $\eta^{-1}:RL\rightarrow\id_\cM$ gets us the isomorphism
  $\Phi(\id_\cN) = \id_\cM$, so $\Phi$ is strong 
  monoidal.
\end{proof}

\begin{prop}
    \label{Tangent structures move across an adjoint equivalence}
    Suppose $(\cN, \T_\cN)$ is a tangent category
    and that $L : \cM \rightleftarrows \cN : R$ is
    an adjoint equivalence.
    Then, $\cM$ admits a tangent structure $\T_\cM$ with tangent functor 
    $T_\cM:= RT_\cN L$.
\end{prop}
\begin{proof}
    By Theorem \ref{Leungs theorem}, there is a Leung functor
    \begin{align*}
        \scL:(\catname{Weil}_1, \otimes_\R) \rightarrow (\End(\cN), \circ).
    \end{align*}
    corresponding to the tangent structure $\T_\cN$ with
    tangent functor $T_\cN$. 
    Consider the composite
    \begin{align*}
        (\catname{Weil}_1, \otimes_\R) \xrightarrow{\scL} (\End(\cN), \circ) \xrightarrow{\Phi} (\End(\cM), \circ)
    \end{align*}
    where $\Phi$ is the functor of 
    Lemma \ref{R dash L is a strong monoidal functor}.
    It is a Leung functor because $\Phi$ is strong
    monoidal and limit preserving, and corresponds to
    a tangent structure $\T_\cM$ on $\cM$ with tangent
    functor 
    \begin{align*}
      \Phi\scL(\Dual) = \Phi(T_\cN) = R T_\cN L.
    \end{align*}
    
\end{proof}

  We are now able to proceed with the main argument which 
  culminates in the tangent structure on affine $\Cinf$-schemes.
\begin{prop}
\label{A tangent structure on Cinffair}
  The tangent structure on $\Cinfring$ with tangent functor $-\otimes_\infty\Dual$
  induces a tangent structure on $\Cinfring_{\catname{co}}$ by restriction.
\end{prop}
\begin{proof}
  If $\scA$ is complete, Proposition \ref{Proposition AW is complete} implies
  that $\scA\otimes_\infty\Dual^{\times n}$ is complete for 
  every natural number $n\geq 1$.
  Since $\Cinfring_{\catname{co}}$ is a full subcategory of $\Cinfring$, 
  it follows by Proposition 
  \ref{Restricting tangent category structure to certain full subcategories}
  that $\Cinfring_{\catname{co}}$ admits a tangent structure
  with tangent functor 
  $-\otimes_\infty\Dual:\Cinfring_{\catname{co}}\rightarrow\Cinfring_{\catname{co}}$.
\end{proof}

Recall that the inclusion
$\iota:\Cinfring_{\catname{co}}\hookrightarrow\Cinfring$ 
exhibits $\Cinfring_{\catname{co}}$ as a full reflective 
subcategory of $\Cinfring$. 
Joyce defines $R_{\catname{co}} := \Gamma\circ\Spec$
\cite{J}*{Definition 4.35}, and proves that 
it is left adjoint to the inclusion $\iota$
\cite{J}*{Theorem 4.36(c)}.

\begin{prop}
    \label{Tangent str on Cinffair dualizes}
    The tangent structure on $\Cinfring_{\catname{co}}$ induces a 
    dual tangent structure on $\Cinfring_{\catname{co}}^{\catname{op}}$ 
    with tangent functor 
    $T_{\catname{co}} := R_\catname{co}\circ \FOmega_{-} \circ \iota$. 
    Furthermore, the dual tangent structure is representable with 
    infinitesimal object $\Dual$.
\end{prop}
\begin{proof}
  Consider any natural number $n\geq 1$.
  Recall the adjoint pair
  \begin{align*}
  \cF\Omega_{-}^{(n)}:\Cinfring\leftrightarrows\Cinfring:-\otimes_\infty\Dual^{\times n}
  \end{align*}
  we constructed
  while proving Theorem \ref{Tangent structure on Cinfring op},
  and let $T_{\catname{co}}^{(n)} := R_{\catname{co}}\circ \cF\Omega_{-}^{(n)}\circ\iota$. 
  One can check using some facts about adjunctions that
  $T_{\catname{co}}^{(n)}:\Cinfring_{\catname{co}}\leftrightarrows\Cinfring_{\catname{co}}:-\otimes_\infty\Dual^{\times n}$
  is an adjoint pair because $-\otimes_\infty\Dual^{\times n}$ restricts
  to $\Cinfring_{\catname{co}}$.
  Proposition \ref{Cockett and Cruttwell dual tangent structure theorem} 
  then implies that the tangent structure
  on $\Cinfring_{\catname{co}}$ dualizes, and that the 
  tangent bundle functor of the dual tangent structure
  is $T_{\catname{co}}$.

  The representability argument is the exact analogue
  of the representability argument  
  in Theorem \ref{Tangent structure on Cinfring op}. 
  Namely, we have natural isomorphisms
  \begin{align*}
    T_{\catname{co}} = (-)^{\Dual}, \quad T_{\catname{co}}^{(n)} = (-)^{\Dual^{\times n}}
  \end{align*}
  because adjunctions flip when considered as functors on the 
  opposite category.
\end{proof}

  We emphasize that exponentiation by $\Dual$ in
  $\Cinfring_{\catname{co}}^{\catname{op}}$ is different from 
  exponentiation by $\Dual$ in $\Cinfringop$ because of the
  presence of the reflection functor $R_{\catname{co}}$.
  The reflection functor is necessary
  because the functor $\FOmega_{-}$
  does not preserve completeness, as the following 
  example shows.

\begin{exam}
  \label{A complete but FOmegaA not complete}
If $\scA$ is a finitely presented $\Cinf$-ring, then so 
is $\FOmega_\scA$. Because finitely presented $\Cinf$-rings 
are always complete, we have to look for a $\Cinf$-ring $\scA$
that is not finitely presented to show that $\FOmega_{-}$
does not preserve completeness. 
Consider the $\Cinf$-ring $\scA:=\Cinf_0(\R)$,
which is complete but not finitely presented 
\cite{J}*{Example 2.18}.
Consider also the $\Cinf$-ring map 
 \begin{align*}
  \catname{germ}_0:\Cinf(\R)\rightarrow\Cinf_0(\R),
   \quad f\mapsto \catname{germ}_0(f) 
 \end{align*}
 that sends a smooth function to its
 germ at $0\in\R$. 
 We obtain the presentation $\Cinf_0(\R) = \Cinf(\R) / I$
 where $I:=\ker (\catname{germ}_0)$ is an ideal that is closed 
 under differentiation.
 Corollary \ref{Tangent locus for ideals closed under differentiation}
 then implies that
 \begin{align*}
  \FOmega_\scA = \Cinf_0(\R) \otimes_\infty \Cinf(\R).
 \end{align*}
 The $\Cinf$-ring $\Cinf_0(\R) \otimes_\infty \Cinf(\R)$
 is finitely generated
 but not fair by \cite{J}*{Example 2.25}, hence not complete.
 The only new content here is the realization that the
 $\Cinf$-ring $\Cinf_0(\R) \otimes_\infty \Cinf(\R)$ from Joyce's example
 is of the form $\FOmega_\scA$ for the complete $\Cinf$-ring $\scA = \Cinf_0(\R)$.
\end{exam}

\begin{thm}
  \label{Caff fg admits a tangent structure}
  The category of affine $\Cinf$-schemes
  admits a tangent structure with tangent bundle
  functor
  \begin{align*}
    T_{\catname{aff}}:\Caff\rightarrow\Caff, \quad T_{\catname{aff}} = \Spec\circ \FOmega_{-} \circ \iota \circ \Gamma.
  \end{align*}
  This tangent structure is representable with
  infinitesimal object $\Spec \Dual$.
\end{thm}
\begin{proof}
    The tangent structure on
    $\Cinfring_{\catname{co}}^{\catname{op}}$ induces a tangent structure
    on $\Caff$ with tangent functor
    \begin{align*}
        T_{\catname{aff}}:\Caff\rightarrow \Caff, 
        \quad T_{\catname{aff}}:=\Spec\circ R_{\catname{co}}\circ \FOmega_{-}\circ \iota \circ \Gamma
    \end{align*}
    by Proposition \ref{Tangent structures move across an adjoint equivalence}
    applied to the adjoint equivalence 
    $\Gamma:\Caff \rightleftarrows \Cinfring_{\catname{co}}^{\catname{op}} : \Spec|_{\Cinfring_{\catname{co}}^{\catname{op}}}$.
    Note that we don't include the domain restriction on $\Spec$ in the notation
    elsewhere in this proof.
    Recalling the definition $R_{\catname{co}} = \Gamma\circ\Spec$,
    \cite{J}*{Proposition 4.34} implies that 
    $\Spec\circ R_{\catname{co}}$ is naturally isomorphic to $\Spec$.
    This implies that $T_{\catname{aff}}$ is naturally isomorphic 
    to $\Spec\circ\FOmega_{-}\circ\iota\circ\Gamma$.

    Since $T_{\catname{co}}$ is right adjoint to $-\times\Dual$
    as endofunctors on $\Cinfring_{\catname{co}}^{\catname{op}}$
    (see Proposition \ref{Tangent str on Cinffair dualizes}),
    it follows that $T_{\catname{aff}}$ is right adjoint to 
    $\Spec\circ(-\times\Dual)\circ\Gamma = -\times\Spec\Dual$ as endofunctors 
    on $\Caff$.
    This means that $T_{\catname{aff}}$ is naturally isomorphic to
    $(-)^{\Spec\Dual}$, which proves our claim about 
    representability. %
  \end{proof}

  Before we compute an example, we 
  briefly introduce the notion of a point determined
  $\Cinf$-ring.
\begin{defn}{\cite{MR}*{Definition 4.1}}
  \label{Defn point determined}
  A $\Cinf$-ring $\scA$ is \emph{point determined}
  if there exists an injective $\Cinf$-ring map
  $\scA\hookrightarrow \prod_{s\in S} \R$.
\end{defn}
  Suppose $\scA$ is a finitely generated $\Cinf$-ring
  with any choice $\scA=\Cinf(\Rn)/I$ of presentation. 
  Then, $\scA$ is point determined if and only if
  any $f\in\Cinf(\Rn)$ such that $f|_{Z(I)}=0$ 
  is an element of $I$ \cite{MR}*{Theorem 4.2(a)}. 
  Here, $Z(I)$ denotes the zeroset of the ideal $I$, 
  that is
  \begin{align*}
    Z(I) := \{ p\in\Rn \ssep f(p)=0 \text{ for all } f\in I \}.
  \end{align*}
  If $M$ is a smooth manifold, then $\Cinf(M)$ is point 
  determined. Many $\Cinf$-rings are not point determined
  though.
  Weil algebras other than $\R$ are not point 
  determined, for instance.

\begin{exam}
  \label{Rewritten normal crossing example}
  Consider the point determined $\Cinf$-ring $\scA := \Cinf(\R^2)/(xy)$.
  The space $\Spec \scA$ is called the \emph{normal crossing} in $\R^2$
  because the $\R$-points $\cX_\scA$ of $\scA$ correspond bijectively to
  the zeroset
  \begin{align*}
    Z(xy) := \{(x,y)\in\R^2 \ssep xy = 0 \}
  \end{align*}
  of the ideal $(xy) \subseteq \Cinf(\R^2)$.

  We write $x,y,v_x,v_y$ to denote the standard coordinate functions on $\R^4$.
  The choice of notation $v_x, v_y$ for the third and fourth 
  coordinate functions is intended to suggest components of a tangent vector.
  Proposition \ref{Computing tangent locus with Lerman Louis method}
  implies that $\FOmega_\scA = \Cinf(\R^4)/(xy, v_x y + x v_y)$.
  This $\Cinf$-ring has nonzero nilpotents, such as the
  equivalence class of the smooth function $x v_y$. In particular, this
  means $\FOmega_\scA$ is not point determined. It is finitely 
  presented though, hence complete. The $\R$-points %
  of $\FOmega_\scA$ correspond bijectively to the zeroset
  \begin{align*}
    Z(xy, v_x y + x v_y) = \{ (x,y,v_x,v_y)\in\R^4 \ssep xy=0, \enspace v_x y + x v_y = 0\},
  \end{align*}
  which is the underlying set of 
  $T_{\catname{aff}}(\Spec \scA) = \Spec \FOmega_\scA$.

  On the relevant zerosets, the
  tangent bundle projection $p_{\Spec\scA}:\Spec\FOmega_\scA\rightarrow\Spec\scA$
  in $\Caff$ is given by
  \begin{align*}
    Z(xy, v_x y + x v_y)\rightarrow Z(xy), \quad (x,y,v_x,v_y)\mapsto (x,y).
  \end{align*}
  We record the fibers of the tangent bundle projection:
  \begin{itemize}
    \item At the singular point $(0,0)\in Z(xy)$ the tangent space is 
    $\{ (0,0,v_x,v_y)\in\R^4 \ssep v_x,v_y\in\R \}$, which
    is two-dimensional. Many tangent vectors, such as 
    $(0,0,1,1)$, do not occur as the velocity of a curve 
    in $Z(xy)$.
    \item At points $(x,0)\in Z(xy)$ with $x\neq 0$, the 
    tangent space is $\{(x,0,v_x,0)\in\R^4 \ssep v_x\in\R \}$. 
    That is, the tangent space is one-dimensional and tangent vectors
    point along the $x$-axis.
    \item Similarly, if $(0,y)\in Z(xy)$ with $y\neq 0$,
    the tangent space is $\{(0,y,0,v_y)\in\R^4 \ssep v_y\in\R \}$.
  \end{itemize}
  Notice that each fiber of the tangent bundle projection
  agrees with the Zariski tangent space from algebraic
  geometry over commutative rings.
\end{exam}

\appendix
\section{Appendix Regarding AI Use}

This research project began in 2024.
As of late July 2026, I had an argument constructing
tangent structures on $\Cinfring$, $\Cinfringop$, 
and the category $\Caff_{\catname{fa}}$ of \emph{fair affine $\Cinf$-schemes}.
A fair affine $\Cinf$-scheme refers to a locally $\Cinf$-ringed space
of the form $\Spec\scA$ where $\scA$ is a fair $\Cinf$-ring.
A necessary ingredient in the argument to obtain the tangent
structure on $\Cinfring_{\catname{fa}}^{\catname{op}}$ and
therefore on $\Caff_{\catname{fa}}$ from the tangent structure on 
$\Cinfringop$ was \cite{MR}*{Lemma 1.15},
as discussed in Remark \ref{Remark about AW fairORgerm determined if A is}.
To generalize the argument I had at the time, I 
only needed
Proposition \ref{Proposition AW is complete}.
However, I was unable to find a proof or counterexample.
As mentioned in the introduction, AI supplied the initial proof.

Additionally, the AI model pointed out that:
\begin{itemize}
  \item It is more elegant to prove that
  $\scA\otimes_\R W$ admits a $\Cinf$-ring structure by identifying a 
  Weil algebra with an endofunctor on $\catname{Euc}$. 
  My initial proof involved taking the sets and operations
  point of view and then showing that the
  set $\scA\otimes_\R W$ together
  with the operations \eqref{eq:operationsOnATensorW} is a $\Cinf$-ring
  by checking the conditions in \cite{LV}*{Definition A.5}.
  \item The proof strategy used to show that 
  $\R$-algebra maps of the form $W\rightarrow \scA$
  and $\scA\rightarrow W$ are automatically $\Cinf$-ring maps
  using the operations 
  \eqref{eq:cinfOpsW}, as opposed to writing $\scA$
  as a colimit of finitely generated $\Cinf$-rings as in \cite{MR}*{Corollary 3.19},
  immediately generalizes to yield both
  Proposition \ref{Maps out of subring plus a nilpotent ideal upgrade}
  and
  Proposition \ref{Maps A to F upgrade}.
\end{itemize}
Both of these resulted in more pleasant arguments,
although I do believe that the originals would have worked.

\end{document}